\documentclass[12pt]{article}

\usepackage{amsmath, amsthm, amssymb}
\usepackage{geometry}
\usepackage[T1]{fontenc}

\newtheorem{theorem}{Theorem}
\newtheorem{lemma}[theorem]{Lemma}
\newtheorem{proposition}[theorem]{Proposition}
\newtheorem{corollary}[theorem]{Corollary}
\newtheorem{definition}[theorem]{Definition}
\newtheorem{remark}[theorem]{Remark}

\title{ Absorbing Empirical Strata for Interacting Particle Systems }

\author{
J.-G.~Attali\thanks{Contact: jean-gabriel.attali@devinci.fr} \\
\small De Vinci Higher Education, De Vinci Research Center, Paris, France
}

\date{}

\begin{document}
\maketitle

\begin{abstract}
We prove a pathwise transport principle for spatial empirical profiles of
finite-spin interacting particle systems: almost surely, empirical limit
sets evolve under the measure semigroup. This yields absorbing stationary
strata, moving empirical tunnels, and historic classes. When local
observables evolve analytically under the measure semigroup, the associated
pathwise macroscopic cores are dynamically isolated: they can neither be
entered nor left at finite time. Under finite-time injectivity, this
rigidity extends to complete empirical profiles: distinct tunnels cannot
merge and stationary strata are dynamically isolated.

For low-temperature two-dimensional Glauber--Ising dynamics, this gives
three invariant sectors associated with the two pure empirical phases and
their complement. The centered sector contains both a stationary
coexistence stratum and a nonstationary Bernoulli tunnel which never reaches
it at finite time. The centered core is equilibrium-null but has full
topological entropy and full Ising pressure. We also obtain absorbing
historic regions and analogous confined empirical tunnels for the voter
model.
\end{abstract}

\section{Introduction}
\label{sec:introduction}

Invariant measures are a basic organizing tool in the theory of interacting
particle systems. They describe stationary regimes, their ergodic components
separate statistically indecomposable phases, and in systems with phase
coexistence they encode the possible equilibrium behaviors; see, among many
references, \cite{Liggett85,Liggett99,Georgii11,FriedliVelenik17}. Here we
take a different point of view and ask what can be said pathwise about a
deterministic configuration whose spatial statistics represent a prescribed
probability law.

Let \(E\) be a finite spin space and consider a translation-covariant
interacting particle system on \(\Omega=E^{\mathbb Z^d}\), with bounded
finite-range single-site rates. For
\(\Lambda_n=[-n,n]^d\cap\mathbb Z^d\), define
\[
        \Pi_n(\sigma)
        :=
        \frac1{|\Lambda_n|}
        \sum_{x\in\Lambda_n}\delta_{\tau_x\sigma}.
\]
If \(\Pi_n(\sigma)\Rightarrow\nu\), then spatial averages along \(\sigma\)
reproduce the local statistics of \(\nu\). We write
\(A_\nu=\{\sigma:\Pi_n(\sigma)\Rightarrow\nu\}\) for the corresponding
empirical stratum. This is the usual notion of genericity for the
\(\mathbb Z^d\)-action along the chosen Følner sequence
\cite{Lindenstrauss01}.

Our main result is a pathwise transport theorem for these empirical profiles.
If \(\sigma\in A_\nu\), then for every finite \(T\),
\[
        \sup_{0\le t\le T}
        d_{\mathrm w}\bigl(\Pi_n(\sigma_t),\nu P_t\bigr)
        \longrightarrow0
        \qquad P_\sigma\text{-a.s.}
\]
More generally, without assuming convergence of the initial empirical
measures, we prove
\(\sup_{0\le t\le T}
d_{\mathrm w}(\Pi_n(\sigma_t),\Pi_n(\sigma)P_t)\to0\) almost surely.

The proof is quenched in the initial configuration. Its main ingredient is a
finite-sample exponential estimate, uniform over arbitrary finite sampling
sets, based on stopped influence-clan localization
\cite{Harris72,Liggett85}, finite-range concentration, and a fixed
discretization of time. The estimate is uniform over all finite nonempty $F\subset\mathbb Z^d$. 

The nonconvergent case is described by
\(V(\sigma)=\operatorname{Acc}\{\Pi_n(\sigma)\}\). On a common
probability-one event, \(V(\sigma_t)=V(\sigma)P_t\) for every \(t\ge0\).
Thus stationary measures generate absorbing empirical strata, nonstationary
measure-valued orbits generate moving empirical tunnels, and invariant sets
of measures generate absorbing historic classes.

A further rigidity appears after projection onto a local observable.
If \(\psi\) is bounded and local and \(t\mapsto\nu P_t\psi\) is real
analytic for every initial law \(\nu\), then the corresponding pathwise
macroscopic core \(S_{C_r^\psi}\) is dynamically isolated: it cannot be
entered or left at finite time. This uses neither stationarity nor
injectivity of the full measure semigroup. The transport theorem identifies
the relevant scalar evolutions for every \(\nu\in V(\sigma)\), and analytic
continuation rules out finite-time entry into a permanently confined regime.

Finite-time injectivity gives a finer rigidity at the level of complete
empirical profiles. Distinct empirical tunnels can meet only when one
measure-valued orbit is a time-shifted tail of the other. In particular, a
stationary empirical stratum is inaccessible from its complement. Thus the
scalar cores and the full empirical strata exhibit two related but distinct
forms of finite-time separation.

We also study the size and robustness of these structures. Empirical
profiles are unchanged by perturbations of asymptotic density zero, leading
naturally to a Besicovitch description. Generic-point and saturated-set
results \cite{Sigmund74,Sigmund77,PfisterSullivan07,Yamamoto,Lacka} then
provide existence and entropy or pressure formulas for the corresponding
empirical classes.

Our main application is low-temperature Glauber--Ising dynamics. It
continues the study of exact magnetization levels and their pathwise subsets
initiated in \cite{AttaliForcing,AttaliParticles}, but replaces
model-specific spin constructions by complete empirical profiles. If
\(\mu^+\) and \(\mu^-\) are the pure phases, every mixture
\(\lambda\mu^++(1-\lambda)\mu^-\) is stationary and determines a dynamically
isolated empirical stratum. In two dimensions, for \(\beta>\beta_c\), the
two pure strata \(X_+=A_{\mu^+}\) and \(X_-=A_{\mu^-}\), together with
\(N=\Omega\setminus(X_+\cup X_-)\), form three pathwise absorbing sectors.
The residual sector \(N\) is not a third equilibrium phase: it contains,
among other structures, the continuum of coexistence strata associated with
the nontrivial mixtures of \(\mu^+\) and \(\mu^-\).

The zero-magnetization core contains both stationary and nonstationary
empirical structures. Let \(\pi_0\) be the symmetric Bernoulli product
measure and let \(\nu_{1/2}=\frac12(\mu^++\mu^-)\). Spin-flip symmetry keeps
the orbit \(\pi_0P_t\) centered, so the same core contains the stationary
stratum \(A_{\nu_{1/2}}\) and the moving empirical tunnel generated by
\(\pi_0\). Finite-time injectivity shows that the latter never reaches
\(A_{\nu_{1/2}}\).

In dimension two, the Aizenman--Higuchi description
\cite{Aizenman80,Higuchi81} sharpens this picture. The centered core has zero
mass under every equilibrium Gibbs state, but is typical under the symmetric
Bernoulli quench and has full Bowen topological entropy and full Ising
pressure. Moreover, \(\pi_0P_t\perp\nu_{1/2}\) for every finite \(t\), even
though \(\pi_0P_t\Rightarrow\nu_{1/2}\) as \(t\to\infty\). Weak relaxation
therefore occurs without finite-time entrance into the limiting stationary
stratum, and in fact through laws that remain singular with respect to the
limiting equilibrium law.

There is also a historic counterpart. If
\(K_\beta=\{\lambda\mu^++(1-\lambda)\mu^-:\lambda\in[0,1]\}\), then there are
configurations whose empirical limit set is exactly \(K_\beta\). The
corresponding saturated class is pathwise absorbing, while the accumulation
set of the empirical magnetization remains \([-m_\beta,m_\beta]\) at every
time. The same spatial subsequences can be used at all times to realize each
value in this interval.

The voter model provides a complementary example. There the confinement
mechanism is conservation rather than phase coexistence: the density of
every translation-invariant law is preserved by the semigroup, so entire
empirical orbits remain inside a fixed density level.

The paper is organized as follows.
Section~\ref{sec:empirical-profiles} introduces empirical profiles and their
limit sets. Section~\ref{sec:empirical-transport} proves the transport
principle. Sections~\ref{sec:besicovitch} and
\ref{sec:saturated-sets} develop the Besicovitch and topological aspects.
Section~\ref{sec:macroscopic-cores} studies macroscopic projections,
analytic isolation, and empirical tunnels. Section~\ref{sec:ips-applications}
treats Glauber--Ising dynamics and the voter model, and
Section~\ref{sec:discussion} concludes.

\section{Empirical profiles and generic strata}
\label{sec:empirical-profiles}

Let \(E\) be a finite set and let
\[
        \Omega=E^{\mathbb Z^d}
\]
be equipped with the product topology and its Borel sigma-field. For
\(i\in\mathbb Z^d\), we denote by \(\tau_i\) the spatial shift:
\[
        (\tau_i\sigma)_x=\sigma_{x+i},
        \qquad x\in\mathbb Z^d.
\]
We write
\[
        \Lambda_n=[-n,n]^d\cap\mathbb Z^d.
\]

Let \(\mathcal P(\Omega)\) denote the space of probability measures on
\(\Omega\), endowed with the topology of weak convergence. Since
\(\Omega\) is compact, \(\mathcal P(\Omega)\) is compact. We denote by
\[
        \mathcal M_\tau(\Omega)
        :=
        \left\{
        \nu\in\mathcal P(\Omega):
        \nu\circ\tau_i^{-1}=\nu
        \text{ for every }i\in\mathbb Z^d
        \right\}
\]
the compact convex set of translation-invariant probability measures.

For a configuration \(\sigma\in\Omega\), its empirical spatial profile in
\(\Lambda_n\) is the probability measure on \(\Omega\) defined by
\[
        \Pi_n(\sigma)
        :=
        \frac1{|\Lambda_n|}
        \sum_{i\in\Lambda_n}\delta_{\tau_i\sigma}.
\]
Thus \(\Pi_n(\sigma)\) records the distribution of the translates of
\(\sigma\) seen from uniformly chosen sites in \(\Lambda_n\).

Since \(\mathcal P(\Omega)\) is compact, the sequence
\((\Pi_n(\sigma))_{n\ge1}\) has at least one subsequential weak limit for
every \(\sigma\in\Omega\). This leads naturally to the following object.

\begin{definition}[Empirical limit set]
For \(\sigma\in\Omega\), we denote by
\[
        V(\sigma)
        :=
        \operatorname{Acc}\bigl(\Pi_n(\sigma)\bigr)
\]
the set of weak subsequential limits of its empirical spatial profiles.
Equivalently,
\[
        V(\sigma)
        =
        \bigcap_{N\ge1}
        \overline{\{\Pi_n(\sigma):n\ge N\}}.
\]
\end{definition}

Thus \(V(\sigma)\) records all asymptotic empirical profiles carried by
the configuration. The case in which \(V(\sigma)\) is a singleton
corresponds to the usual notion of a generic point, whereas a
non-singleton empirical limit set describes spatially historic
behaviour.

We first record some elementary structural properties.

\begin{lemma}[Translation invariance of empirical limits]
\label{lem:empirical-limits-translation-invariant}
Let \(\sigma\in\Omega\). Every weak limit point of
\((\Pi_n(\sigma))_{n\ge1}\) is translation-invariant. In particular,
\[
        V(\sigma)\subset\mathcal M_\tau(\Omega).
\]
\end{lemma}

\begin{proof}
Let \(\nu\) be a weak limit point of \((\Pi_n(\sigma))\), and let
\(\Pi_{n_k}(\sigma)\Rightarrow\nu\). It is enough to prove that
\[
        \int f\circ\tau_z\,d\nu
        =
        \int f\,d\nu
\]
for every local continuous function \(f\) and every
\(z\in\mathbb Z^d\).

For each \(n\),
\[
\begin{aligned}
        \int f\circ\tau_z\,d\Pi_n(\sigma)
        &=
        \frac1{|\Lambda_n|}
        \sum_{i\in\Lambda_n}
        f(\tau_z\tau_i\sigma)                                      \\
        &=
        \frac1{|\Lambda_n|}
        \sum_{i\in\Lambda_n}
        f(\tau_{i+z}\sigma).
\end{aligned}
\]
Therefore
\[
        \left|
        \int f\circ\tau_z\,d\Pi_n(\sigma)
        -
        \int f\,d\Pi_n(\sigma)
        \right|
        \le
        2\|f\|_\infty
        \frac{|(\Lambda_n+z)\triangle\Lambda_n|}{|\Lambda_n|}.
\]
Since \((\Lambda_n)\) is a Følner sequence, the last term tends to \(0\).
Passing to the subsequence \(n_k\) gives
\[
        \int f\circ\tau_z\,d\nu
        =
        \int f\,d\nu.
\]
Thus \(\nu\) is translation-invariant.
\end{proof}

The empirical limit sets associated with the centered boxes have one
additional property that will be useful later.

\begin{lemma}[Compactness and connectedness of empirical limit sets]
\label{lem:empirical-limit-set-connected}
For every \(\sigma\in\Omega\), the set \(V(\sigma)\) is nonempty,
compact, and connected.
\end{lemma}

\begin{proof}
Nonemptiness and compactness follow from the compactness of
\(\mathcal P(\Omega)\). It remains to prove connectedness.

Fix any metric \(d_{\mathrm w}\) generating the weak topology on
\(\mathcal P(\Omega)\). We first observe that
\[
        d_{\mathrm w}
        \bigl(\Pi_{n+1}(\sigma),\Pi_n(\sigma)\bigr)
        \longrightarrow0.
\]
Indeed, the two empirical measures differ only through the change of
normalization and through the sites in
\(\Lambda_{n+1}\setminus\Lambda_n\). More precisely, their total
variation distance is bounded by
\[
        2\frac{|\Lambda_{n+1}\setminus\Lambda_n|}
                {|\Lambda_{n+1}|},
\]
up to an immaterial equivalent normalization, and this quantity tends
to \(0\) because
\[
        \frac{|\Lambda_{n+1}\setminus\Lambda_n|}
             {|\Lambda_{n+1}|}
        \longrightarrow0.
\]
Hence successive terms of the sequence
\((\Pi_n(\sigma))\) become arbitrarily close.

Suppose now that \(V(\sigma)\) were disconnected. Then there would
exist two nonempty disjoint compact sets \(K_1,K_2\) such that
\[
        V(\sigma)=K_1\cup K_2.
\]
Since \(K_1\) and \(K_2\) are disjoint and compact,
\[
        \delta:=d_{\mathrm w}(K_1,K_2)>0.
\]
For all sufficiently large \(n\),
\[
        d_{\mathrm w}
        \bigl(\Pi_{n+1}(\sigma),\Pi_n(\sigma)\bigr)
        <\frac{\delta}{3}.
\]
Since both \(K_1\) and \(K_2\) contain limit points of the sequence,
the sequence must pass infinitely often from a neighborhood of \(K_1\)
to a neighborhood of \(K_2\). Each such passage contains a term whose
distance from both \(K_1\) and \(K_2\) is bounded away from zero.
By compactness, a subsequence of these intermediate terms has a limit
point outside \(K_1\cup K_2\), contradicting
\(V(\sigma)=K_1\cup K_2\).

Thus \(V(\sigma)\) is connected.
\end{proof}

Combining the two preceding lemmas, we obtain
\[
        V(\sigma)
        \subset\mathcal M_\tau(\Omega),
\]
with \(V(\sigma)\) always a nonempty compact connected set.

We shall use the following terminology.

\begin{definition}[Generic configurations and empirical strata]
Let \(\nu\in\mathcal M_\tau(\Omega)\). We say that
\(\sigma\in\Omega\) is generic for \(\nu\) along the boxes
\((\Lambda_n)\) if
\[
        \Pi_n(\sigma)\Rightarrow\nu.
\]
The empirical stratum associated with \(\nu\) is
\[
        A_\nu
        :=
        \{\sigma\in\Omega:\Pi_n(\sigma)\Rightarrow\nu\}
        =
        \{\sigma\in\Omega:V(\sigma)=\{\nu\}\}.
\]
\end{definition}

More generally, we shall consider configurations carrying an entire
set of asymptotic empirical profiles.

\begin{definition}[Saturated empirical classes]
Let \(K\subset\mathcal M_\tau(\Omega)\) be a nonempty compact set. We
define
\[
        G_K
        :=
        \{\sigma\in\Omega:V(\sigma)=K\}.
\]
We call \(G_K\) the saturated empirical class associated with \(K\).
In particular,
\[
        A_\nu=G_{\{\nu\}}.
\]
By Lemma~\ref{lem:empirical-limit-set-connected}, \(G_K\) can be
nonempty only if \(K\) is connected.
\end{definition}

The sets \(A_\nu\) and \(G_K\) are the basic empirical objects of this
paper. Our main question is how they are transported by a
translation-covariant interacting particle system. At the level of a
single empirical profile, the expected evolution is
\[
        \nu\longmapsto\nu P_t.
\]
At the level of an empirical limit set, this suggests the set-valued
evolution
\[
        K\longmapsto KP_t
        :=
        \{\nu P_t:\nu\in K\}.
\]
The main transport theorem will show that these deterministic
measure-level evolutions are realized pathwise by the stochastic
dynamics of individual configurations.

We next record the measurability of the empirical strata.

\begin{lemma}[Measurability of empirical strata]
\label{lem:empirical-strata-borel}
For every \(\nu\in\mathcal M_\tau(\Omega)\), the set $A_\nu$
is Borel.
\end{lemma}

\begin{proof}
Let \((f_m)_{m\ge1}\) be a countable convergence-determining family of
bounded local continuous functions. Then \(\sigma\in A_\nu\) if and
only if, for every \(m\ge1\),
\[
        \frac1{|\Lambda_n|}
        \sum_{i\in\Lambda_n}f_m(\tau_i\sigma)
        \longrightarrow
        \int f_m\,d\nu.
\]
For each \(m\), this convergence condition is Borel, since each finite
average is continuous. Taking the countable intersection over
\(m\ge1\) proves the claim.
\end{proof}

The next elementary fact identifies the probabilistic meaning of an
empirical stratum for an ergodic law.

\begin{lemma}[Ergodic measures have typical empirical strata]
\label{lem:ergodic-measures-full-generic-stratum}
Let \(\nu\in\mathcal M_\tau(\Omega)\). If \(\nu\) is ergodic under the
\(\mathbb Z^d\)-action, then
\[
        \nu(A_\nu)=1.
\]
\end{lemma}

\begin{proof}
Let \((f_m)_{m\ge1}\) be a countable convergence-determining family of
local functions. By the pointwise ergodic theorem for amenable group actions, applied to the tempered Følner sequence $(\Lambda_n)$, for each \(m\),
\[
        \frac1{|\Lambda_n|}
        \sum_{i\in\Lambda_n}f_m(\tau_i\sigma)
        \longrightarrow
        \int f_m\,d\nu
\]
for \(\nu\)-almost every \(\sigma\). Intersecting the corresponding
full-measure sets over \(m\ge1\), we obtain a set of full
\(\nu\)-measure on which the above convergence holds for every \(m\).
Since the family \((f_m)\) is convergence-determining, this is exactly
\[
        \Pi_n(\sigma)\Rightarrow\nu.
\]
Thus
\[
        \nu(A_\nu)=1.
\]
\end{proof}

For non-ergodic measures, genericity and typicality separate. Suppose,
for instance, that
\[
        \nu
        =
        \lambda\nu_1+(1-\lambda)\nu_2,
        \qquad 0<\lambda<1,
\]
where \(\nu_1\) and \(\nu_2\) are distinct ergodic
translation-invariant measures. Then a \(\nu\)-typical configuration
is \(\nu_1\)-generic with probability \(\lambda\) and
\(\nu_2\)-generic with probability \(1-\lambda\). In particular,
\[
        \nu(A_\nu)=0.
\]
Nevertheless, \(A_\nu\) may be nonempty even though \(\nu\) is
non-ergodic. We shall later use results from topological dynamics to
produce generic points for broad classes of invariant measures,
including non-ergodic mixtures arising in phase coexistence.

This distinction between genericity and typicality will play an
important role throughout the paper. Spatial ergodicity makes
\(A_\nu\) typical under \(\nu\), whereas dynamical stationarity will
make \(A_\nu\) invariant under the interacting particle system.
Neither property is required for the existence of generic
configurations.

More generally, configurations for which \(V(\sigma)\) is not a
singleton exhibit persistent spatially historic behaviour. Their
empirical limit sets will be transported as whole objects by the
dynamics. This leads naturally to the saturated classes \(G_K\), which
will later connect the empirical transport theorem with generic-point
and saturated-set theory, thermodynamic formalism, and the coexistence
geometry of the Ising model.

The next section establishes the main empirical transport principle.
In its strongest form, it states that, on every compact time interval,
the empirical profile of the evolved configuration is asymptotically
obtained by applying the measure semigroup directly to the initial
empirical profile. The transport of generic strata and of entire
empirical limit sets will follow as consequences.

\section{Empirical transport under finite-range dynamics}
\label{sec:empirical-transport}

For every finite nonempty set \(F\subset\mathbb Z^d\), define
\[
        \Pi_F(\sigma)
        :=
        \frac1{|F|}
        \sum_{x\in F}\delta_{\tau_x\sigma}.
\]
The centered boxes
\[
        \Lambda_n=[-n,n]^d\cap\mathbb Z^d
\]
correspond to the particular choice \(F=\Lambda_n\), in which case we
write \(\Pi_n=\Pi_{\Lambda_n}\).

The aim of this section is to prove a shape-free pathwise transport
principle for spatial empirical profiles. The key estimate is
finite-sample and exponential: for every bounded local observable \(f\),
every finite \(T\), and every \(\varepsilon>0\), there exist constants
\(C,c>0\), depending only on \(f,T,\varepsilon\) and the dynamics, such
that for every deterministic initial configuration \(\sigma\) and every
finite nonempty \(F\subset\mathbb Z^d\),
\[
\mathbb P_\sigma\left(
        \sup_{0\le t\le T}
        \left|
        \int f\,d\Pi_F(\sigma_t)
        -
        \int f\,d\bigl(\Pi_F(\sigma)P_t\bigr)
        \right|
        >\varepsilon
        \right)
        \le
        C e^{-c|F|}.
\]

As a consequence, if \((F_n)\) is any deterministic sequence of finite
nonempty subsets of \(\mathbb Z^d\) satisfying
\[
        \sum_{n\ge1} e^{-c|F_n|}<\infty
        \qquad\text{for every }c>0,
\]
then, for every deterministic \(\sigma\), every bounded local \(f\), and
every finite \(T\),
\[
        \sup_{0\le t\le T}
        \left|
        \int f\,d\Pi_{F_n}(\sigma_t)
        -
        \int f\,d\bigl(\Pi_{F_n}(\sigma)P_t\bigr)
        \right|
        \longrightarrow0
        \qquad
        P_\sigma\text{-a.s.}
\]
In particular, the simple condition
\[
        \frac{|F_n|}{\log(n+1)}
        \longrightarrow\infty
\]
is sufficient.

For every weak metric \(d_{\mathrm w}\) generated by a countable
convergence-determining family of bounded local functions, the same
argument yields
\[
        \sup_{0\le t\le T}
        d_{\mathrm w}\bigl(
        \Pi_{F_n}(\sigma_t),
        \Pi_{F_n}(\sigma)P_t
        \bigr)
        \longrightarrow0
        \qquad
        P_\sigma\text{-a.s.}
\]
on every compact time interval.

The comparison is made directly with the finite-sample empirical profile
transported by the semigroup. No convergence assumption on
\(\Pi_{F_n}(\sigma)\) is required. The geometry of the sampling scheme
enters only in later structural questions, such as translation
invariance or connectedness of empirical limit sets, not in the
transport mechanism itself.

\subsection{Graphical construction and stopped influence clans}

We make explicit the graphical representation used below. Since the
single-site rates are bounded and have finite range, we use a site-based
marked Harris construction. For each $x\in\mathbb Z^d$, let
$\mathcal H_x$ be an independent marked Poisson process of rate
$\bar c<\infty$. A mark $u$ attached to $x$ specifies a single-site
update at $x$. There is a fixed finite set $K\subset\mathbb Z^d$ such
that the updated value at $x$ is a measurable function of the
pre-update spins in
\[
        x+A(u),
        \qquad A(u)\subset K.
\]
Thus a mark attached to $x$ changes only the spin at $x$, and all
possible spatial dependencies of the update lie in the fixed finite
neighborhood $x+K$. The auxiliary mark includes all randomness needed
to perform the update.

For a finite set $A\subset\mathbb Z^d$ and $t\ge0$, the backward
influence clan from $A$ at time $t$ is obtained by the usual backward
exploration of the marked Poisson processes. Whenever a mark attached
to a currently active site $z$ is encountered, the sites in
$z+A(u)$ are added to the potential ancestor set. The exploration is
non-explosive on bounded time intervals; equivalently, it is dominated
by the finite-range continuous-time branching process used in the
influence-clan estimate below.

\begin{lemma}[Stopped-clan locality]
\label{lem:stopped-clan-locality}
Let $A\subset D\subset\mathbb Z^d$ be finite and let $t<\infty$.
Run the backward graphical exploration from $A$ at time $t$, stopping
when either it reaches time $0$ without leaving $D$, or an examined mark
attached to a currently active site $z\in D$ creates an ancestor in
$z+A(u)\setminus D$. Denote the latter event by
\[
        B_D(A,t).
\]
Then
\[
        B_D(A,t)
        \in
        \sigma\!\left(
          \mathcal H_z\!\restriction_{[0,t]}:
          z\in D
        \right).
\]
Consequently, if $D_1\cap D_2=\varnothing$, then for arbitrary finite
$A_i\subset D_i$ and $t_i<\infty$,
\[
        B_{D_1}(A_1,t_1)
        \quad\text{and}\quad
        B_{D_2}(A_2,t_2)
\]
are independent.
\end{lemma}

\begin{proof}
Explore the marked Poisson processes backwards from $A\times\{t\}$,
examining marks only at currently active sites. As long as the
exploration has not left $D$, every active site belongs to $D$, and
hence every next mark that must be examined is attached to a site of
$D$. At such a mark, the auxiliary variable $u$ determines the finite
set $A(u)\subset K$ of possible predecessors. Therefore one can decide,
using that mark alone, whether an ancestor outside $D$ has been created.

At the first exit from $D$, there is no need to inspect the graphical
history of the newly created outside ancestor: its creation already
determines the event $B_D(A,t)$. Hence the stopped exploration, and in
particular its exit event, is measurable with respect to the marked
processes attached to sites of $D$ during $[0,t]$.

If $D_1$ and $D_2$ are disjoint, the corresponding stopped explorations
are measurable with respect to disjoint families of independent marked
Poisson processes. Their exit events are therefore independent.
\end{proof}

We now specialize this localization to bounded local observables.

\begin{corollary}[Localized graphical approximation]
\label{cor:localized-graphical-approximation}
Let $f$ be a bounded local function with finite support
$\Delta_f\subset\mathbb Z^d$. For $x\in\mathbb Z^d$, $R\ge1$, and
$t\ge0$, set
\[
        A_x:=x+\Delta_f,
        \qquad
        D_{x,R}:=x+\Delta_f+B_R,
\]
and write
\[
        B_{x,R}(t):=B_{D_{x,R}}(A_x,t).
\]

There exists a random variable $F_{x,R}(t)$, measurable with respect to
\[
        \sigma\!\left(
          \mathcal H_z\!\restriction_{[0,t]}:
          z\in D_{x,R}
        \right),
\]
such that
\[
        |F_{x,R}(t)|\le \|f\|_\infty
\]
and, for every deterministic initial configuration $\sigma$,
\[
        F_{x,R}(t)=f(\tau_x\sigma_t)
        \qquad\text{on }B_{x,R}(t)^c.
\]
Consequently,
\[
        \bigl|
        \mathbb E_\sigma F_{x,R}(t)
        -
        P_t f(\tau_x\sigma)
        \bigr|
        \le
        2\|f\|_\infty\,
        \mathbb P_\sigma(B_{x,R}(t)).
\]
Moreover, for every $T<\infty$ there exist
$C_{f,T},c_T>0$ such that
\[
        \sup_{x\in\mathbb Z^d}
        \sup_{\sigma\in\Omega}
        \sup_{0\le t\le T}
        \mathbb P_\sigma(B_{x,R}(t))
        \le
        C_{f,T}e^{-c_T R}.
\]
Finally, for each fixed $R$ there exists $\rho_R<\infty$ such that
\[
        \|x-y\|_\infty>\rho_R
        \quad\Longrightarrow\quad
        D_{x,R}\cap D_{y,R}=\varnothing.
\]
Hence, for deterministic $\sigma$, both fields
\[
        \bigl(\mathbf 1_{B_{x,R}(t)}\bigr)_{x\in\mathbb Z^d}
        \qquad\text{and}\qquad
        \bigl(F_{x,R}(t)\bigr)_{x\in\mathbb Z^d}
\]
are finite-range dependent.
\end{corollary}

\begin{proof}
Perform the stopped exploration of
Lemma~\ref{lem:stopped-clan-locality} inside $D_{x,R}$. If the
exploration reaches time $0$ without leaving $D_{x,R}$, evaluate the
resulting spins in $x+\Delta_f$ from the deterministic initial
configuration and apply $f$. If the exploration attempts to leave
$D_{x,R}$, complete the truncated construction using any fixed
deterministic boundary convention. This defines $F_{x,R}(t)$ and gives
\[
        |F_{x,R}(t)|\le\|f\|_\infty.
\]
On $B_{x,R}(t)^c$ no boundary value is ever used, so the truncated and
full graphical constructions coincide on $x+\Delta_f$ at time $t$.
Hence
\[
        F_{x,R}(t)=f(\tau_x\sigma_t)
        \qquad\text{on }B_{x,R}(t)^c.
\]
Therefore
\[
\begin{aligned}
\bigl|
\mathbb E_\sigma F_{x,R}(t)
-
P_tf(\tau_x\sigma)
\bigr|
=
\bigl|
\mathbb E_\sigma
\bigl[
F_{x,R}(t)-f(\tau_x\sigma_t)
\bigr]
\bigr| \le
2\|f\|_\infty
\mathbb P_\sigma(B_{x,R}(t)).
\end{aligned}
\]

The exponential bound on
$\mathbb P_\sigma(B_{x,R}(t))$ is exactly the finite-speed
influence-clan estimate proved below. Since $D_{x,R}$ is a translate of
a fixed finite set, sufficiently separated translates are disjoint.
The finite-range dependence assertions then follow from
Lemma~\ref{lem:stopped-clan-locality} and independence of the sitewise
marked Poisson processes.
\end{proof}

\subsection{Locality and maximal influence clans}

Let \(f\) be a bounded local function, and let
\(\Delta\subset\mathbb Z^d\) be a finite set such that \(f\) depends only
on the spins in \(\Delta\).

For a finite set \(B\subset\mathbb Z^d\) and \(t\ge0\), let
\(\mathcal C_t(B)\) denote the spatial trace of the backward influence
exploration from \(B\times\{t\}\) down to time \(0\), that is, the set
of all sites visited by the exploration at any intermediate time.

Since the dynamics has bounded rates and finite range, this exploration
is dominated by a finite-range continuous-time branching random walk.
Let \(R_0<\infty\) be the interaction range, let \(c_*<\infty\) be a
uniform upper bound on the total update rate at one site, and let
\(N_0<\infty\) bound the cardinality of the dependence neighbourhood
involved in one update.

Write
\[
        \operatorname{rad}\mathcal C_t(B)
        :=
        \max\{
        \operatorname{dist}(y,B):
        y\in\mathcal C_t(B)
        \}.
\]

If the backward exploration reaches distance larger than \(R\) from
\(B\) during the time interval \([0,t]\), with \(t\le T\), then the
dominating branching random walk contains a genealogical path with at
least
\[
        \left\lfloor\frac{R}{R_0}\right\rfloor
\]
jumps before time \(T\). The expected number of genealogical paths of
length \(q\) occurring before time \(T\) is bounded by
\[
        |B|\frac{(c_*N_0T)^q}{q!}.
\]
Consequently,
\[
\mathbb P\left(
        \sup_{0\le t\le T}
        \operatorname{rad}\mathcal C_t(B)>R
        \right)
\le
|B|
\sum_{q\ge\lfloor R/R_0\rfloor}
        \frac{(c_*N_0T)^q}{q!}.
\]
In particular, for every \(T<\infty\) and every finite \(B\), there exist
constants \(C_{B,T},c_T>0\) such that
\[
\mathbb P\left(
        \sup_{0\le t\le T}
        \operatorname{rad}\mathcal C_t(B)>R
        \right)
\le
C_{B,T}e^{-c_TR},
\qquad R\ge1.
\]

For \(R\ge1\), let \(f_{t,R}\) be a local approximation of \(P_tf\)
obtained by running the graphical construction only inside the
\(R\)-neighbourhood of \(\Delta\), with an arbitrary fixed boundary
condition outside. On the event
\[
        \operatorname{rad}\mathcal C_t(\Delta)\le R,
\]
the entire backward exploration from \(\Delta\times\{t\}\) remains
inside this neighbourhood, and the truncated and full graphical
constructions therefore agree on \(\Delta\) at time \(t\). Hence
\[
        \|P_tf-f_{t,R}\|_\infty
        \le
        2\|f\|_\infty
        \mathbb P\bigl(
        \operatorname{rad}\mathcal C_t(\Delta)>R
        \bigr).
\]
Thus, for every \(T<\infty\),
\[
        \sup_{0\le t\le T}
        \|P_tf-f_{t,R}\|_\infty
        \le
        C_{f,T}e^{-c_TR}.
\]

In particular, \(P_tf\) is a uniform limit of local continuous functions,
uniformly for \(t\) in compact intervals. Hence \(P_tf\) is continuous
for every \(t\ge0\).

We shall also use continuity in time. Since \(f\) is local, \(Lf\) is
bounded and local, and Dynkin's formula gives
\[
        P_tf-P_sf
        =
        \int_s^t P_rLf\,dr,
        \qquad 0\le s\le t.
\]
Therefore
\[
        \|P_tf-P_sf\|_\infty
        \le
        \|Lf\|_\infty |t-s|.
\]
It follows that
\[
        (\mu,t)\longmapsto \mu(P_tf)
\]
is continuous on
\(\mathcal P(\Omega)\times[0,T]\).

\subsection{Shape-free exponential transport}
\label{subsec:shape-free-exp}

The preceding graphical localization allows us to separate the
probabilistic transport mechanism from the geometry of the spatial
sampling sets.

For every finite nonempty set $F\subset\mathbb Z^d$, define
\[
        \Pi_F(\sigma)
        :=
        \frac1{|F|}
        \sum_{x\in F}\delta_{\tau_x\sigma},
\]
and, for a bounded local function $f$,
\[
        S_F^f(t)
        :=
        \int f\,d\Pi_F(\sigma_t)
        =
        \frac1{|F|}
        \sum_{x\in F} f(\tau_x\sigma_t).
\]
Translation covariance gives exactly
\[
        \mathbb E_\sigma S_F^f(t)
        =
        \int f\,d\bigl(\Pi_F(\sigma)P_t\bigr).
\]
No geometric property of $F$ is involved in this identity.

We first isolate the concentration argument which replaces the balanced
residue-class estimate used for boxes.

\begin{lemma}[Concentration under finite-range dependence]
\label{lem:finite-range-concentration}
Let $(X_x)_{x\in\mathbb Z^d}$ be a bounded random field,
$|X_x|\le b$, and suppose that there exists $\rho<\infty$ such that
whenever $A,B\subset\mathbb Z^d$ satisfy
\[
        \operatorname{dist}_\infty(A,B)>\rho,
\]
the families $(X_x)_{x\in A}$ and $(X_x)_{x\in B}$ are independent.
Then, for every $u>0$, there exist constants $C,c>0$, depending only
on $u,b,\rho$ and $d$, such that for every finite nonempty
$F\subset\mathbb Z^d$,
\[
        \mathbb P\left(
        \left|
        \frac1{|F|}
        \sum_{x\in F}(X_x-\mathbb EX_x)
        \right|>u
        \right)
        \le
        C e^{-c|F|}.
\]
No regularity assumption on $F$ is required.
\end{lemma}

\begin{proof}
Choose an integer $\ell>\rho$ and partition $\mathbb Z^d$ into the
$q=\ell^d$ residue classes modulo $\ell$ coordinatewise. Let
$F_j$ be the intersection of $F$ with the $j$-th class and put
$m_j:=|F_j|$. Within each nonempty $F_j$, the variables are jointly
independent.

Set
\[
        \lambda
        :=
        \frac{|F|u}{\sum_{j=1}^q\sqrt{m_j}},
\]
where empty classes make no contribution to the denominator. If
\[
        \left|
        \sum_{x\in F}(X_x-\mathbb EX_x)
        \right|>|F|u,
\]
then for at least one $j$,
\[
        \left|
        \sum_{x\in F_j}(X_x-\mathbb EX_x)
        \right|
        >
        \lambda\sqrt{m_j}.
\]
By Cauchy--Schwarz,
\[
        \left(\sum_{j=1}^q\sqrt{m_j}\right)^2
        \le
        q\sum_{j=1}^q m_j
        =
        q|F|,
\]
and therefore
\[
        \lambda^2
        \ge
        \frac{|F|u^2}{q}.
\]
Hoeffding's inequality within each color class, followed by a union
bound over the fixed number $q$ of classes, yields
\[
        \mathbb P\left(
        \left|
        \frac1{|F|}
        \sum_{x\in F}(X_x-\mathbb EX_x)
        \right|>u
        \right)
        \le
        2q
        \exp\left(
        -c_b\frac{|F|u^2}{q}
        \right),
\]
for a constant $c_b>0$ depending only on the uniform bound $b$.
\end{proof}

The main finite-sample estimate is now independent of the shape of the
sampling set.

\begin{proposition}[Uniform exponential empirical transport]
\label{prop:exponential-empirical-transport}
Let $f$ be a bounded local function and let $T<\infty$. For every
$\varepsilon>0$, there exist constants
\[
        C=C(f,T,\varepsilon)<\infty,
        \qquad
        c=c(f,T,\varepsilon)>0,
\]
depending also on the dynamics, such that for every deterministic
initial configuration $\sigma$ and every finite nonempty
$F\subset\mathbb Z^d$,
\[
\mathbb P_\sigma\left(
        \sup_{0\le t\le T}
        \left|
        \int f\,d\Pi_F(\sigma_t)
        -
        \int f\,d\bigl(\Pi_F(\sigma)P_t\bigr)
        \right|
        >\varepsilon
        \right)
        \le
        C e^{-c|F|}.
\]
The constants are independent of the location, geometry and cardinal
distribution of $F$, and of the deterministic initial configuration.
\end{proposition}

\begin{proof}
Let $\Delta_f$ be a finite support of $f$, and write
$M:=\|f\|_\infty$. The case $M=0$ is trivial, so assume $M>0$.

\medskip
\noindent
\emph{Step 1: graphical truncation at fixed accuracy.}
Set
\[
        a:=\frac{\varepsilon}{16M}.
\]
By Corollary~\ref{cor:localized-graphical-approximation}, for every
$R\ge1$,
\[
        p_R
        :=
        \sup_{x\in\mathbb Z^d}
        \sup_{\sigma\in\Omega}
        \sup_{0\le t\le T}
        \mathbb P_\sigma(B_{x,R}(t))
        \le
        C_{f,T}e^{-c_TR}.
\]
Choose $R=R(f,T,\varepsilon)$ so large that
\[
        p_R
        \le
        \min\left\{
        \frac a2,\,
        \frac{\varepsilon}{32M}
        \right\}.
\]
The radius $R$ is fixed from now on and, in particular, does not depend
on $F$.

For fixed $t\le T$, the indicators
\[
        \bigl(
        \mathbf 1_{B_{x,R}(t)}
        \bigr)_{x\in\mathbb Z^d}
\]
have a deterministic finite dependence range. Since
$\mathbb E_\sigma\mathbf 1_{B_{x,R}(t)}\le p_R$, the event
\[
        \frac1{|F|}
        \sum_{x\in F}\mathbf 1_{B_{x,R}(t)}>a
\]
implies
\[
        \frac1{|F|}
        \sum_{x\in F}
        \left(
        \mathbf 1_{B_{x,R}(t)}
        -
        \mathbb E_\sigma\mathbf 1_{B_{x,R}(t)}
        \right)
        >
        a-p_R
        \ge
        \frac a2.
\]
Lemma~\ref{lem:finite-range-concentration} therefore gives
\[
        \mathbb P_\sigma\left(
        \frac1{|F|}
        \sum_{x\in F}\mathbf 1_{B_{x,R}(t)}>a
        \right)
        \le
        C_1e^{-c_1|F|},
\]
uniformly in $F,\sigma$ and $t\le T$.

Let $F_{x,R}(t)$ be the localized graphical approximation of
Corollary~\ref{cor:localized-graphical-approximation}. On the
complementary event,
\[
\begin{aligned}
\left|
\frac1{|F|}
\sum_{x\in F}
\bigl(
f(\tau_x\sigma_t)-F_{x,R}(t)
\bigr)
\right|
\le
\frac{2M}{|F|}
\sum_{x\in F}\mathbf 1_{B_{x,R}(t)}
\le
2Ma
=
\frac{\varepsilon}{8}.
\end{aligned}
\]

\medskip
\noindent
\emph{Step 2: concentration of the localized field.}
For fixed $R$ and $t$, the field
\[
        \bigl(F_{x,R}(t)\bigr)_{x\in\mathbb Z^d}
\]
has a deterministic finite dependence range and is uniformly bounded
by $M$. Hence
Lemma~\ref{lem:finite-range-concentration} gives
\[
\mathbb P_\sigma\left(
\left|
\frac1{|F|}
\sum_{x\in F}
\bigl(
F_{x,R}(t)-\mathbb E_\sigma F_{x,R}(t)
\bigr)
\right|
>
\frac{\varepsilon}{8}
\right)
\le
C_2e^{-c_2|F|}.
\]
Moreover,
\[
\begin{aligned}
\left|
\frac1{|F|}
\sum_{x\in F}\mathbb E_\sigma F_{x,R}(t)
-
\int f\,d\bigl(\Pi_F(\sigma)P_t\bigr)
\right|
\le
\frac1{|F|}
\sum_{x\in F}
2M p_R
\le
\frac{\varepsilon}{16}.
\end{aligned}
\]
Combining the truncation error, the centered concentration estimate and
the deterministic bias, we obtain, uniformly in $t\le T$,
\[
\mathbb P_\sigma\left(
\left|
S_F^f(t)
-
\int f\,d\bigl(\Pi_F(\sigma)P_t\bigr)
\right|
>
\frac{\varepsilon}{2}
\right)
\le
C_3e^{-c_3|F|}.
\]

\medskip
\noindent
\emph{Step 3: temporal oscillations.}
Let $\bar c<\infty$ be a common rate for the independent dominating
Poisson clocks. For $s,h\ge0$, let
\[
        R_{s,h}
        :=
        \left\{
        z\in\mathbb Z^d:
        \text{the dominating clock at $z$ rings at least once in }
        [s,s+h]
        \right\}.
\]
Since the dynamics is single-site, if no site of $x+\Delta_f$ rings
during $[s,s+h]$, then the spins in $x+\Delta_f$ remain unchanged
throughout this interval. Hence
\[
\sup_{s\le t\le s+h}
\left|
S_F^f(t)-S_F^f(s)
\right|
\le
\frac{2M|\Delta_f|}{|F|}
\left|
R_{s,h}\cap(F+\Delta_f)
\right|.
\]
For every finite $F$,
\[
        |F+\Delta_f|
        \le
        |\Delta_f|\,|F|.
\]
The indicators
\[
        \mathbf 1_{\{z\in R_{s,h}\}},
        \qquad z\in\mathbb Z^d,
\]
are independent Bernoulli variables with parameter
\[
        p(h)=1-e^{-\bar c h}\le\bar c h.
\]
Choose $h=h(f,\varepsilon)>0$ sufficiently small that
\[
        p(h)|\Delta_f|
        <
        \frac{\varepsilon}
        {16M|\Delta_f|}.
\]
Set
\[
        a:=\frac{\varepsilon}{8M|\Delta_f|}.
\]
The preceding bound shows that the event on the left implies
\[
        |\mathcal R_{s,h}\cap(F+\Delta_f)|>a|F|.
\]
On the other hand,
\[
        \mathbb E|\mathcal R_{s,h}\cap(F+\Delta_f)|
        =
        p(h)|F+\Delta_f|
        \le p(h)|\Delta_f||F|
        \le \frac a2|F|.
\]
Since the indicators defining this random variable are independent
Bernoulli variables, a Chernoff bound yields
\[
        P_\sigma\!\left(
        |\mathcal R_{s,h}\cap(F+\Delta_f)|>a|F|
        \right)
        \le C_4e^{-c_4|F|},
\]
with constants independent of \(F,\sigma\), and \(s\le T\).

The deterministic comparison orbit satisfies
\[
\begin{aligned}
\left|
\int f\,d\bigl(\Pi_F(\sigma)P_t\bigr)
-
\int f\,d\bigl(\Pi_F(\sigma)P_s\bigr)
\right|
=
\left|
\int (P_tf-P_sf)\,d\Pi_F(\sigma)
\right|
\le
\|Lf\|_\infty |t-s|.
\end{aligned}
\]
Shrinking $h$ if necessary, we may assume that this quantity is at most
$\varepsilon/4$ whenever $|t-s|\le h$.

\medskip
\noindent
\emph{Step 4: a fixed time mesh.}
Choose deterministic mesh points
\[
        0=t_0<t_1<\cdots<t_J=T
\]
with mesh size at most $h$. The number
\[
        J\le \left\lceil\frac Th\right\rceil+1
\]
depends only on $f,T,\varepsilon$ and the dynamics, and not on $F$.

At every mesh point, the fixed-time estimate of Step~2 controls the
error by $\varepsilon/2$ except on an event of probability at most
$C_3e^{-c_3|F|}$. On every mesh interval, Step~3 controls the stochastic
oscillation by $\varepsilon/4$, while the deterministic comparison orbit
moves by at most $\varepsilon/4$.

A union bound over this fixed finite collection of mesh points and mesh
intervals yields
\[
\mathbb P_\sigma\left(
        \sup_{0\le t\le T}
        \left|
        S_F^f(t)
        -
        \int f\,d\bigl(\Pi_F(\sigma)P_t\bigr)
        \right|
        >\varepsilon
        \right)
        \le
        C e^{-c|F|},
\]
with constants independent of $F$ and $\sigma$.
\end{proof}

\subsection{Almost-sure transport along arbitrary sampling schemes}
\label{subsec:arbitrary-sampling}

Proposition~\ref{prop:exponential-empirical-transport} yields an
almost-sure transport theorem for deterministic sampling schemes with
no geometric regularity.

\begin{definition}[Exponentially summable sampling]
\label{def:exp-summable}
A sequence $(F_n)_{n\ge1}$ of finite nonempty subsets of
$\mathbb Z^d$ is called exponentially summable if
\[
        \sum_{n=1}^\infty e^{-c|F_n|}
        <
        \infty
        \qquad
        \text{for every }c>0.
\]
\end{definition}

\begin{theorem}[Shape-free pathwise empirical transport]
\label{thm:shape-free-transport}
Let $(F_n)$ be an exponentially summable deterministic sequence of
finite nonempty subsets of $\mathbb Z^d$. Then, for every deterministic
initial configuration $\sigma$, every bounded local function $f$, and
every $T<\infty$,
\[
        \sup_{0\le t\le T}
        \left|
        \int f\,d\Pi_{F_n}(\sigma_t)
        -
        \int f\,d\bigl(\Pi_{F_n}(\sigma)P_t\bigr)
        \right|
        \longrightarrow0
        \qquad P_\sigma\text{-a.s.}
\]
No Følner, nesting, connectedness, boundary or shape assumption on
$(F_n)$ is required.

If $(f_m)_{m\ge1}$ is a countable convergence-determining family of
bounded local functions with $\|f_m\|_\infty\le1$ and
\[
        d_w(\mu,\eta)
        :=
        \sum_{m\ge1}
        2^{-m}
        \left|
        \int f_m\,d\mu-\int f_m\,d\eta
        \right|,
\]
then, on a $P_\sigma$-full event,
\[
        \sup_{0\le t\le T}
        d_w\left(
        \Pi_{F_n}(\sigma_t),
        \Pi_{F_n}(\sigma)P_t
        \right)
        \longrightarrow0
\]
for every $T<\infty$.
\end{theorem}

\begin{proof}
Fix a bounded local function $f$, an integer $T\ge1$, and
$k\ge1$. Proposition~\ref{prop:exponential-empirical-transport} gives
constants $C_{f,T,k}<\infty$ and $c_{f,T,k}>0$ such that
\[
\mathbb P_\sigma\left(
\sup_{0\le t\le T}
\left|
\int f\,d\Pi_{F_n}(\sigma_t)
-
\int f\,d\bigl(\Pi_{F_n}(\sigma)P_t\bigr)
\right|
>
\frac1k
\right)
\le
C_{f,T,k}e^{-c_{f,T,k}|F_n|}.
\]
By exponential summability, the right-hand side is summable in $n$.
Borel--Cantelli therefore implies that the displayed event occurs only
finitely often. Intersecting over $k\ge1$ gives the first assertion.

For the weak metric, intersect further over the countable family
$(f_m)_{m\ge1}$. On the resulting full-probability event, for every
fixed $M$,
\[
\begin{aligned}
\sup_{0\le t\le T}
d_w\left(
\Pi_{F_n}(\sigma_t),
\Pi_{F_n}(\sigma)P_t
\right)
\le
\sum_{m=1}^M
2^{-m}
\sup_{0\le t\le T}
\left|
\Pi_{F_n}(\sigma_t)(f_m)
-
\Pi_{F_n}(\sigma)P_t f_m
\right|
+
2^{1-M}.
\end{aligned}
\]
For fixed $M$, the finite sum tends to zero as $n\to\infty$. Hence
\[
\limsup_{n\to\infty}
\sup_{0\le t\le T}
d_w\left(
\Pi_{F_n}(\sigma_t),
\Pi_{F_n}(\sigma)P_t
\right)
\le
2^{1-M}.
\]
Letting $M\to\infty$ proves the weak-metric statement. Finally,
intersecting over integer $T\ge1$ gives a single full-probability event
on which the conclusion holds on every compact time interval.
\end{proof}

\begin{corollary}[Transport of empirical limits]
\label{cor:transport-empirical-limits}
Let \((F_n)\) satisfy the assumptions of Theorem~\ref{thm:shape-free-transport},
and let \(\sigma\in\Omega\) be deterministic. Then, on a common
\(\mathbb P_\sigma\)-full event, for every \(t\ge0\),
\[
        V_F(\sigma_t)
        =
        V_F(\sigma)P_t,
\]
where
\[
        V_F(\sigma)
        :=
        \operatorname{Acc}\{\Pi_{F_n}(\sigma):n\ge1\}.
\]

In particular, if
\[
        \Pi_{F_n}(\sigma)\Rightarrow \nu,
\]
then, for every \(T<\infty\),
\[
        \sup_{0\le t\le T}
        d_w\bigl(\Pi_{F_n}(\sigma_t),\nu P_t\bigr)
        \longrightarrow 0
        \qquad \mathbb P_\sigma\text{-a.s.}
\]
Hence
\[
        \sigma_t\in A_{\nu P_t}
        \qquad\text{for every }t\ge0
\]
whenever \(F_n=\Lambda_n\).
\end{corollary}

\begin{proof}
Fix the probability-one event on which the weak-metric conclusion of
Theorem~\ref{thm:shape-free-transport} holds on every compact time
interval.

Let \(t\ge0\). If \(\eta\in V_F(\sigma_t)\), choose a subsequence
\((n_k)\) such that
\[
        \Pi_{F_{n_k}}(\sigma_t)\Rightarrow\eta.
\]
By compactness of \(\mathcal P(\Omega)\), after passing to a further
subsequence we may assume
\[
        \Pi_{F_{n_k}}(\sigma)\Rightarrow\nu
\]
for some \(\nu\in V_F(\sigma)\). Since
\[
        d_w\bigl(
        \Pi_{F_{n_k}}(\sigma_t),
        \Pi_{F_{n_k}}(\sigma)P_t
        \bigr)\longrightarrow0
\]
and \(\mu\mapsto\mu P_t\) is continuous, it follows that
\[
        \eta=\nu P_t.
\]
Thus
\[
        V_F(\sigma_t)\subset V_F(\sigma)P_t.
\]

Conversely, let \(\nu\in V_F(\sigma)\), and choose \((n_k)\) such that
\[
        \Pi_{F_{n_k}}(\sigma)\Rightarrow\nu.
\]
Continuity of \(\mu\mapsto\mu P_t\), together with Theorem~\ref{thm:shape-free-transport},
gives
\[
        \Pi_{F_{n_k}}(\sigma_t)\Rightarrow\nu P_t,
\]
so \(\nu P_t\in V_F(\sigma_t)\). Hence
\[
        V_F(\sigma_t)=V_F(\sigma)P_t.
\]

If \(\Pi_{F_n}(\sigma)\Rightarrow\nu\), compactness and joint continuity of
\((\mu,t)\mapsto\mu P_t\) on
\(\mathcal P(\Omega)\times[0,T]\) give
\[
        \sup_{0\le t\le T}
        d_w\bigl(\Pi_{F_n}(\sigma)P_t,\nu P_t\bigr)\longrightarrow0.
\]
The final assertion follows from Theorem~\ref{thm:shape-free-transport}.
\end{proof}

The abstract summability condition admits a simple and essentially
logarithmic sufficient criterion.

\begin{corollary}[Logarithmic growth criterion]
\label{cor:log-growth}
If
\[
        \frac{|F_n|}{\log(n+1)}
        \longrightarrow\infty,
\]
then $(F_n)$ is exponentially summable. Hence all conclusions of
Theorem~\ref{thm:shape-free-transport} hold.
\end{corollary}

\begin{proof}
Fix $c>0$. For all sufficiently large $n$,
\[
        |F_n|
        \ge
        \frac{2}{c}\log(n+1),
\]
and therefore
\[
        e^{-c|F_n|}
        \le
        (n+1)^{-2}.
\]
The conclusion follows by comparison with the convergent $p$-series.
\end{proof}

\begin{remark}[The logarithmic scale]
\label{rem:log-scale}
The logarithmic order cannot be discarded for arbitrary sampling
schemes. Consider a range-zero independent spin-refresh dynamics and
choose the sets $F_n$ pairwise disjoint with
\[
        |F_n|\sim C\log n
\]
for some fixed $C>0$. At any fixed positive time, empirical deviations
on the different $F_n$ are independent. For a nonconstant one-site
observable, standard large-deviation estimates give, for every
sufficiently small fixed $\varepsilon>0$,
\[
        \mathbb P\left(
        \left|
        \Pi_{F_n}(\sigma_t)(f)
        -
        \Pi_{F_n}(\sigma)P_t f
        \right|
        >\varepsilon
        \right)
        =
        \exp\bigl(
        -I_t(\varepsilon)|F_n|+o(|F_n|)
        \bigr),
\]
where $I_t(\varepsilon)\downarrow0$ as $\varepsilon\downarrow0$.
Given $C<\infty$, one may therefore choose $\varepsilon>0$ such that
$CI_t(\varepsilon)<1$. The corresponding deviation probabilities are
then nonsummable, and the second Borel--Cantelli lemma gives deviations
infinitely often almost surely.

Thus a bound of the form $|F_n|\asymp\log n$ is not sufficient
uniformly over arbitrary sampling schemes, whereas
$|F_n|/\log n\to\infty$ is.
\end{remark}

\subsection{Discrete-time finite-range dynamics}
\label{subsec:pca-transport}

The same transport mechanism has a simpler discrete-time counterpart.
Let \(P\) be a translation-covariant probabilistic cellular automaton
on
\[
        \Omega=S^{\mathbb Z^d},
\]
with finite interaction range. Thus, conditionally on the present
configuration, the updates at different sites are independent, and the
law of the updated spin at \(x\) depends only on the configuration in a
fixed finite neighbourhood of \(x\).

Let
\[
        (\sigma_k)_{k\ge0}
\]
denote the corresponding discrete-time Markov chain.

For a bounded local function \(f\), a fixed integer \(k\), and a
deterministic initial configuration \(\sigma\), the random variable
\[
        f(\tau_x\sigma_k)
\]
depends only on the update variables in a deterministic neighbourhood
of \(x\) whose radius grows at most linearly with \(k\). Hence, for
fixed \(k\), the field
\[
        \bigl(f(\tau_x\sigma_k)\bigr)_{x\in\mathbb Z^d}
\]
has finite dependence range.

Translation covariance gives exactly
\[
        \mathbb E_\sigma
        \left[
        \int f\,d\Pi_n(\sigma_k)
        \right]
        =
        \int f\,d\bigl(\Pi_n(\sigma)P^k\bigr).
\]
A finite-range coloring argument and Hoeffding's inequality therefore
give the same spatial law of large numbers as in continuous time, now
without any influence-clan truncation or temporal discretization.

\begin{proposition}[Empirical transport for finite-range PCA]
\label{prop:pca-empirical-transport}
Let \(P\) be a translation-covariant finite-range probabilistic cellular
automaton on \(S^{\mathbb Z^d}\). Then, for every deterministic initial
configuration \(\sigma\), every bounded local function \(f\), and every
\(K<\infty\),
\[
        \max_{0\le k\le K}
        \left|
        \int f\,d\Pi_n(\sigma_k)
        -
        \int f\,d\bigl(\Pi_n(\sigma)P^k\bigr)
        \right|
        \longrightarrow0
        \qquad P_\sigma\text{-almost surely}.
\]
Consequently,
\[
        \max_{0\le k\le K}
        d_{\mathrm w}\bigl(
        \Pi_n(\sigma_k),
        \Pi_n(\sigma)P^k
        \bigr)
        \longrightarrow0
        \qquad P_\sigma\text{-almost surely}.
\]
\end{proposition}

\begin{proof}
Fix \(k\). If \(f\) has support \(\Delta\), then
\(f(\tau_x\sigma_k)\) depends only on update variables contained in a
finite neighbourhood of \(x+\Delta\), whose radius depends on \(k\) and
the interaction range but not on \(x\), \(n\), or the initial
configuration.

The lattice can therefore be partitioned into finitely many residue
classes such that, within each class, the random variables
\(f(\tau_x\sigma_k)\) are independent. Hoeffding's inequality gives
exponential concentration of
\[
        \int f\,d\Pi_n(\sigma_k)
\]
around its expectation. Since
\[
        \mathbb E_\sigma
        \left[
        \int f\,d\Pi_n(\sigma_k)
        \right]
        =
        \int f\,d\bigl(\Pi_n(\sigma)P^k\bigr),
\]
Borel--Cantelli yields the assertion for fixed \(k\).

Taking the intersection over the finitely many times
\(0\le k\le K\) proves the first statement. Intersecting further over a
countable convergence-determining family of bounded local functions
gives the weak-metric statement.
\end{proof}

Exactly as in continuous time, this implies:

\begin{corollary}[Discrete-time transport of empirical structures]
\label{cor:pca-empirical-structures}
If \(\sigma\in A_\nu\), then
\[
        \sigma_k\in A_{\nu P^k}
        \qquad\text{for every }k\ge0
\]
on a common probability-one event. More generally,
\[
        V(\sigma_k)=V(\sigma)P^k
        \qquad\text{for every }k\ge0
\]
almost surely.
\end{corollary}

A simple consequence is that periodic measure-valued dynamics lift
directly to periodic pathwise empirical behavior. This phenomenon occurs
naturally for synchronous interacting systems. Dai Pra, Louis and
R{\oe}lly~\cite{DaiPraLouisRoelly2002} consider a class of
shift-invariant finite-range probabilistic cellular automata with
parallel updating and show that some Gibbs measures, although not
stationary for the PCA, are periodic with period two.

More precisely, let \(\nu_{0}\) be such a translation-invariant Gibbs
measure and set
\[
        \nu_1=\nu_{0}P.
\]
Then
\[
        \nu_1\neq\nu_{0},
        \qquad
        \nu_1P=\nu_{0}.
\]
Since \(P\) commutes with spatial translations, both \(\nu_{0}\) and
\(\nu_1\) are translation invariant. Hence, whenever
\(\sigma\in A_{\nu_{0}}\), Corollary~\ref{cor:pca-empirical-structures}
gives, on a common probability-one event,
\[
        \sigma_{2k}\in A_{\nu_{0}},
        \qquad
        \sigma_{2k+1}\in A_{\nu_1}
        \qquad\text{for every }k\ge0.
\]
Thus the synchronous dynamics produces a pathwise empirical
two-cycle,
\[
        A_{\nu_{0}}
        \longleftrightarrow
        A_{\nu_1}.
\]
In particular, the empirical profile of an individual deterministic
configuration need not approach a stationary stratum: it may instead
follow a nontrivial periodic orbit of translation-invariant measures.

\section{Besicovitch geometry and stability under the dynamics}
\label{sec:besicovitch}

Spatial empirical profiles only record asymptotic spatial frequencies.
They are therefore insensitive to perturbations supported on sets of
zero asymptotic density. This suggests comparing configurations through
the density of the sites on which they differ.

For $\sigma,\eta\in\Omega$, define
\[
    d_B(\sigma,\eta)
    :=
    \limsup_{n\to\infty}
    \frac{1}{|\Lambda_n|}
    \bigl|\{x\in\Lambda_n:\sigma_x\neq\eta_x\}\bigr|,
\]
and write
\[
    \sigma\sim_B\eta
    \qquad\Longleftrightarrow\qquad
    d_B(\sigma,\eta)=0.
\]

This is the natural $\mathbb Z^d$ analogue of the Besicovitch
pseudometric used in symbolic dynamics. Such density-based
pseudometrics have also been used to study local lattice dynamics,
notably cellular automata; see
\cite{BlanchardFormentiKurka,KwietniakLackaOprocha2017}.
Here it is particularly adapted to empirical profiles: zero
Besicovitch distance means that the two configurations differ only on
a set invisible to spatial empirical averages.

The first observation is that empirical limit sets are constant on
Besicovitch equivalence classes.

\begin{lemma}[Besicovitch invariance of empirical profiles]
\label{lem:besicovitch-local}
Let \(f:\Omega\to\mathbb R\) be a bounded local function with finite
support \(\Delta\). Then, for every \(\sigma,\eta\in\Omega\),
\[
\limsup_{n\to\infty}
\left|
        \int f\,d\Pi_n(\sigma)
        -
        \int f\,d\Pi_n(\eta)
\right|
\le
        2\|f\|_\infty |\Delta|\,
        d_{\mathrm B}(\sigma,\eta).
\]
Consequently,
\[
        d_{\mathrm B}(\sigma,\eta)=0
        \quad\Longrightarrow\quad
        V(\sigma)=V(\eta).
\]
In particular, every empirical stratum \(A_\nu\) and every saturated
empirical class \(G_K\) is a union of Besicovitch equivalence classes.
\end{lemma}

\begin{proof}
Let
\[
        D=D(\sigma,\eta)
        :=
        \{y\in\mathbb Z^d:\sigma_y\neq\eta_y\}.
\]
The values \(f(\tau_x\sigma)\) and \(f(\tau_x\eta)\) can differ only if
\[
        (x+\Delta)\cap D\neq\varnothing.
\]
Hence
\[
\begin{aligned}
\left|
        \int f\,d\Pi_n(\sigma)
        -
        \int f\,d\Pi_n(\eta)
\right|
&\le
        \frac{2\|f\|_\infty}{|\Lambda_n|}
        \bigl|
        \{x\in\Lambda_n:(x+\Delta)\cap D\neq\varnothing\}
        \bigr|                                                   \\
&\le
        \frac{2\|f\|_\infty}{|\Lambda_n|}
        \sum_{z\in\Delta}
        |D\cap(\Lambda_n+z)|.
\end{aligned}
\]
For every fixed \(z\in\mathbb Z^d\), the F{\o}lner property gives
\[
        \limsup_{n\to\infty}
        \frac{|D\cap(\Lambda_n+z)|}{|\Lambda_n|}
        =
        d_{\mathrm B}(\sigma,\eta).
\]
Taking the limsup therefore yields
\[
\limsup_{n\to\infty}
\left|
        \int f\,d\Pi_n(\sigma)
        -
        \int f\,d\Pi_n(\eta)
\right|
\le
        2\|f\|_\infty|\Delta|\,
        d_{\mathrm B}(\sigma,\eta).
\]

If \(d_{\mathrm B}(\sigma,\eta)=0\), the empirical averages of every
bounded local function differ by \(o(1)\). Using a countable
convergence-determining family of bounded local functions, we obtain
\[
        d_{\mathrm w}\bigl(\Pi_n(\sigma),\Pi_n(\eta)\bigr)
        \longrightarrow0.
\]
Two sequences in the compact metric space \(\mathcal P(\Omega)\) whose
mutual distance tends to zero have the same set of accumulation points.
Hence
\[
        V(\sigma)=V(\eta).
\]
\end{proof}

We next show that Besicovitch equivalence is preserved by the dynamics.
Couple the processes started from \(\sigma\) and \(\eta\) using the same
graphical realization.

\begin{proposition}[Propagation of zero Besicovitch distance]
\label{prop:besicovitch-propagation}
If
\[
        d_{\mathrm B}(\sigma,\eta)=0,
\]
then, under the canonical graphical coupling,
\[
        d_{\mathrm B}(\sigma_t,\eta_t)=0
        \qquad\text{for every }t\ge0
\]
on a common probability-one event.
\end{proposition}

\begin{proof}
Fix \(T<\infty\) and let
\[
        D_0
        :=
        \{x\in\mathbb Z^d:\sigma_x\neq\eta_x\}.
\]
For \(R\ge1\), let \(G_{x,R,T}\) be the event that every backward
influence path reaching \((x,t)\), for some \(t\in[0,T]\), remains
inside \(B(x,R)\) down to time \(0\).

By the maximal influence-clan estimate of
Section~\ref{sec:empirical-transport}, there exist constants
\(C_T,c_T>0\), independent of \(x\), such that
\[
        \mathbb P(G_{x,R,T}^{\,c})
        \le
        C_Te^{-c_TR},
        \qquad R\ge1.
\]
On \(G_{x,R,T}\), if
\[
        B(x,R)\cap D_0=\varnothing,
\]
then the two coupled processes have identical initial data on every site
which can influence \(x\) before time \(T\). Hence
\[
        \sigma_t(x)=\eta_t(x)
        \qquad\text{for every }0\le t\le T.
\]
It follows that
\[
\begin{aligned}
\{x\in\Lambda_n:\exists t\in[0,T],\,
        \sigma_t(x)\neq\eta_t(x)\}
\subset{}
\{x\in\Lambda_n:B(x,R)\cap D_0\neq\varnothing\}
\cup
\{x\in\Lambda_n:G_{x,R,T}^{\,c}\}.
\end{aligned}
\]

Since \(d_{\mathrm B}(\sigma,\eta)=0\), the \(R\)-neighbourhood of
\(D_0\) has asymptotic density zero for every fixed \(R\). Indeed, with
\[
        B_R=\{z\in\mathbb Z^d:|z|_\infty\le R\},
\]
we have
\[
\bigl|
\{x\in\Lambda_n:B(x,R)\cap D_0\neq\varnothing\}
\bigr|
\le
\sum_{z\in B_R}
        |D_0\cap(\Lambda_n+z)|.
\]
For every fixed \(z\in\mathbb Z^d\), the Følner property gives
\[
\limsup_{n\to\infty}
\frac{|D_0\cap(\Lambda_n+z)|}{|\Lambda_n|}
=
d_{\mathrm B}(\sigma,\eta)
=
0.
\]
Since \(B_R\) is finite,
\[
\limsup_{n\to\infty}
\frac1{|\Lambda_n|}
\bigl|
\{x\in\Lambda_n:B(x,R)\cap D_0\neq\varnothing\}
\bigr|
=0.
\]

For fixed \(R\) and \(T\), the field
\[
        \bigl(\mathbf 1_{G_{x,R,T}^{\,c}}\bigr)_{x\in\mathbb Z^d}
\]
is stationary and ergodic under spatial shifts of the graphical
environment. Therefore, almost surely,
\[
\frac1{|\Lambda_n|}
\sum_{x\in\Lambda_n}
        \mathbf 1_{G_{x,R,T}^{\,c}}
\longrightarrow
        \mathbb P(G_{0,R,T}^{\,c})
\le C_Te^{-c_TR}.
\]
Combining the preceding estimates yields, almost surely,
\[
\limsup_{n\to\infty}
\frac1{|\Lambda_n|}
\bigl|
\{x\in\Lambda_n:\exists t\in[0,T],\,
        \sigma_t(x)\neq\eta_t(x)\}
\bigr|
\le
C_Te^{-c_TR}.
\]
Since
\[
\{x\in\Lambda_n:\sigma_t(x)\neq\eta_t(x)\}
\subset
\{x\in\Lambda_n:\exists s\in[0,T],\,
        \sigma_s(x)\neq\eta_s(x)\}
\]
for every \(t\in[0,T]\), we obtain
\[
        \sup_{0\le t\le T}
        d_{\mathrm B}(\sigma_t,\eta_t)
        \le
        C_Te^{-c_TR}
        \qquad\text{almost surely}.
\]

Intersecting over \(R\in\mathbb N\) and letting \(R\to\infty\) gives
\[
        \sup_{0\le t\le T}
        d_{\mathrm B}(\sigma_t,\eta_t)=0
        \qquad\text{almost surely}.
\]
Finally, intersecting over integer \(T\ge1\) yields the result on a
common probability-one event.
\end{proof}

Combining Lemma~\ref{lem:besicovitch-local} and
Proposition~\ref{prop:besicovitch-propagation}, if
\[
        \sigma\sim_{\mathrm B}\eta,
\]
then, under the canonical graphical coupling,
\[
        \sigma_t\sim_{\mathrm B}\eta_t
        \quad\text{and}\quad
        V(\sigma_t)=V(\eta_t)
        \qquad\text{for every }t\ge0
\]
almost surely. Together with
Corollary \ref{cor:transport-empirical-limits},
\[
        V(\sigma_t)=V(\sigma)P_t,
\]
this shows that empirical transport is compatible with Besicovitch
equivalence.

In particular, if
\(K\subset\mathcal M_\tau(\Omega)\) is nonempty, compact and connected
and satisfies
\[
        KP_t=K
        \qquad\text{for every }t\ge0,
\]
then \(G_K\) is both Besicovitch-saturated and pathwise absorbing.
Likewise, if \(\nu\) is stationary, then \(A_\nu\) is both
Besicovitch-saturated and pathwise absorbing.

\section{Generic points, saturated sets, and thermodynamic size}
\label{sec:saturated-sets}

The empirical transport theorem determines the stochastic evolution of a
spatial empirical profile once that profile is realized by an individual
configuration. We now recall the complementary static input from
topological dynamics: which invariant measures, or families of invariant
measures, can be realized as empirical limits, and how large are their sets
of realizations?

The existence of generic points for arbitrary invariant measures under
specification goes back to Sigmund
\cite{Sigmund74,Sigmund77}. The theory was subsequently developed toward
entropy and pressure formulas for generic and saturated sets, notably by
Pfister and Sullivan \cite{PfisterSullivan07}. For the spatial
$\mathbb Z^d$ setting considered here, the direct inputs are Yamamoto's
generic-point theorem \cite{Yamamoto} and the saturated-set theorem of
Ren, Tian and Zhou \cite{RenTianZhou}.

Throughout this section,
\[
        \Omega=S^{\mathbb Z^d},
        \qquad
        \mathcal M_\tau(\Omega)
\]
denotes the set of translation-invariant probability measures on the full
shift, and empirical measures are taken along the centered boxes
\[
        \Lambda_n=[-n,n]^d\cap\mathbb Z^d.
\]

\subsection{Generic empirical strata}

Recall that
\[
        A_\nu
        :=
        \{\sigma\in\Omega:
        \Pi_n(\sigma)\Rightarrow\nu\},
        \qquad
        \nu\in\mathcal M_\tau(\Omega).
\]
If $\nu$ is translation-ergodic, the pointwise ergodic theorem gives
\[
        \nu(A_\nu)=1.
\]
Ergodicity is not required, however, for the existence of generic points.

The result we use directly is Yamamoto's theorem for
$\mathbb Z^d$-actions with the almost product property
\cite[Theorem~1.1]{Yamamoto}. The full shift has the specification
property and hence the almost product property. Moreover, the boxes used
in \cite{Yamamoto} are
\[
        \{x\in\mathbb Z^d:
        |x_i|<n,\ 1\le i\le d\}
        =
        \Lambda_{n-1},
\]
so that the empirical averages there coincide, up to reindexing, with
those used here.

\begin{theorem}[Generic strata {\cite[Theorem~1.1]{Yamamoto}}]
\label{thm:generic-points}
For every
\[
        \nu\in\mathcal M_\tau(\Omega),
\]
\[
        {
        A_\nu\neq\varnothing.
        }
\]
Moreover, for every continuous potential
$\varphi:\Omega\to\mathbb R$,
\[
        {
        P^B(A_\nu,\varphi)
        =
        h(\nu)+\int\varphi\,d\nu.
        }
\]
In particular,
\[
        {
        h_{\mathrm{top}}^B(A_\nu)=h(\nu).
        }
\]
\end{theorem}

The theorem makes explicit the distinction between genericity and
typicality. For example, suppose that
\[
        \nu
        =
        \lambda\nu_1+(1-\lambda)\nu_2,
        \qquad 0<\lambda<1,
\]
where $\nu_1$ and $\nu_2$ are distinct translation-ergodic measures.
Then a $\nu$-typical configuration is generic for one of the ergodic
components rather than for their nontrivial mixture. Hence
\[
        \nu(A_\nu)=0,
        \qquad
        A_\nu\neq\varnothing.
\]
Thus a non-ergodic invariant measure may label a nonempty empirical
stratum while assigning zero probability to that stratum itself.

Combining 
Corollary~\ref{cor:transport-empirical-limits} with Theorem~\ref{thm:generic-points} gives its pathwise
interpretation. For every
$\nu\in\mathcal M_\tau(\Omega)$ one may choose a deterministic
$\sigma\in A_\nu$ such that, on a common $P_\sigma$-full event,
\[
        \Pi_n(\sigma_t)\Rightarrow\nu P_t
        \qquad\text{for every }t\ge0,
\]
or equivalently,
\[
        \sigma_t\in A_{\nu P_t}
        \qquad\text{for every }t\ge0.
\]
If $\nu$ is stationary,
\[
        \nu P_t=\nu,
        \qquad t\ge0,
\]
then every $\sigma\in A_\nu$ satisfies
\[
        P_\sigma\left(
        \sigma_t\in A_\nu
        \text{ for every }t\ge0
        \right)=1.
\]
Hence every stationary translation-invariant measure, ergodic or not,
labels a nonempty pathwise absorbing empirical stratum.

\subsection{Saturated empirical sets}

We next consider configurations whose empirical profiles need not
converge. Recall
\[
        V(\sigma)
        :=
        \operatorname{Acc}\bigl(\Pi_n(\sigma)\bigr)
\]
and, for a nonempty compact set
$K\subset\mathcal M_\tau(\Omega)$, define
\[
        G_K
        :=
        \{\sigma\in\Omega:V(\sigma)=K\}.
\]

By Lemma~\ref{lem:empirical-limit-set-connected}, every empirical limit
set $V(\sigma)$ is compact and connected. In the full shift these
necessary conditions are also sufficient.

For the converse realization result we use the saturated-set theorem of
Ren, Tian and Zhou \cite[Theorem~1.1]{RenTianZhou}. Their theorem applies
to amenable group actions with the specification and uniform separation
properties, along tempered F{\o}lner sequences satisfying the required
growth condition. The full shift $S^{\mathbb Z^d}$ has the specification
property and is expansive; expansiveness implies the uniform separation
property in their setting
\cite[Theorem~3.3]{RenTianZhou}. The centered boxes
$(\Lambda_n)$ form a tempered F{\o}lner sequence and satisfy
\[
    \frac{|\Lambda_n|}{\log n}\longrightarrow\infty.
\]
Hence their theorem applies directly to the empirical measures considered
here.

\begin{theorem}[Saturated empirical sets
{\cite[Theorem~1.1]{RenTianZhou}}]
\label{thm:saturated-realization}
Let
\[
        K\subset\mathcal M_\tau(\Omega)
\]
be nonempty, compact, and connected. Then
\[
        {
        G_K\neq\varnothing
        }
\]
and
\[
        {
        h_{\mathrm{top}}^B(G_K)
        =
        \inf_{\nu\in K}h(\nu).
        }
\]
\end{theorem}

The nonemptiness is also explicit in the lower-bound construction of
\cite[Theorem~5.1]{RenTianZhou}, where a closed subset of $G_K$ is
constructed.

Thus a deterministic configuration may realize not only a prescribed
invariant measure but an entire continuum of asymptotic local statistics.
Combining Corollary~\ref{cor:transport-empirical-limits}  with Theorem~\ref{thm:saturated-realization}
gives the corresponding pathwise
statement. For every $\sigma\in G_K$, on a common $P_\sigma$-full event,
\[
        {
        V(\sigma_t)=KP_t
        \qquad\text{for every }t\ge0,
        }
\]
where
\[
        KP_t
        :=
        \{\nu P_t:\nu\in K\}.
\]

In particular, if
\[
        KP_t=K
        \qquad\text{for every }t\ge0,
\]
then
\[
        P_\sigma\left(
        \sigma_t\in G_K
        \text{ for every }t\ge0
        \right)=1,
        \qquad
        \sigma\in G_K.
\]
Hence $G_K$ is a nonempty pathwise absorbing historic class. Its
configurations may have no limiting empirical profile even though their
complete set of empirical accumulation points is preserved by the
stochastic dynamics.

\subsection{Thermodynamic size}

The preceding static results also quantify the size of the empirical
structures transported by the dynamics.

For $Z\subset\Omega$, let
\[
        h_{\mathrm{top}}^B(Z)
\]
denote Bowen topological entropy for the spatial $\mathbb Z^d$-action
along $(\Lambda_n)$, and for a continuous potential
$\varphi:\Omega\to\mathbb R$, let
\[
        P^B(Z,\varphi)
\]
denote the corresponding Bowen pressure. We write $h(\nu)$ for
measure-theoretic entropy and $P(\varphi)$ for the topological pressure
of the full shift.

For generic strata, Theorem~\ref{thm:generic-points} gives
\[
        h_{\mathrm{top}}^B(A_\nu)=h(\nu)
\]
and
\[
        P^B(A_\nu,\varphi)
        =
        h(\nu)+\int\varphi\,d\nu.
\]
These formulas hold without an ergodicity assumption. Thus a stratum may
be negligible under its defining measure while remaining large from the
topological or thermodynamic point of view.

In particular, if $\nu$ is a measure of maximal entropy for the full
shift, then
\[
        h_{\mathrm{top}}^B(A_\nu)
        =
        h(\nu)
        =
        \log|S|.
\]
If $\nu$ is an equilibrium measure for $\varphi$, then
\[
        h(\nu)+\int\varphi\,d\nu=P(\varphi),
\]
and therefore
\[
        P^B(A_\nu,\varphi)=P(\varphi).
\]

By monotonicity, whenever
\[
        A_\nu\subset Z\subset\Omega,
\]
we consequently have
\begin{equation}
%\label{eq:thermodynamic-lower-bound-stratum}
        h_{\mathrm{top}}^B(Z)\ge h(\nu),
        \qquad
        P^B(Z,\varphi)
        \ge
        h(\nu)+\int\varphi\,d\nu.
\end{equation}
Hence a pathwise set containing the generic stratum of a
maximal-entropy measure has full Bowen entropy, while one containing the
generic stratum of an equilibrium measure has full pressure.

For historic empirical structures, Theorem~\ref{thm:saturated-realization}
gives the corresponding entropy formula
\[
        {
        h_{\mathrm{top}}^B(G_K)
        =
        \inf_{\nu\in K}h(\nu).
        }
\]
Thus prescribing an entire continuum of empirical accumulation measures
does not make the corresponding set topologically negligible: its Bowen
entropy is determined by the least entropic member of the continuum.

We do not require a pressure formula for $G_K$ below. The pressure
maximality statements in the applications will instead follow directly
from the generic-stratum formula of Yamamoto. 

For the nearest-neighbour Ising interaction at inverse temperature
$\beta$, we shall use the local potential
\[
    \phi_\beta(\sigma)
    :=
    \beta\sum_{i=1}^d \sigma_0\sigma_{e_i},
\]
where $e_1,\ldots,e_d$ are the coordinate unit vectors. With this
convention, the translation-invariant zero-field Gibbs measures are
equilibrium measures for $\phi_\beta$.

\section{Empirical strata inside pathwise macroscopic cores}
\label{sec:macroscopic-cores}

We now project empirical transport onto a bounded local observable
\[
        \psi:\Omega\longrightarrow\mathbb R.
\]
For \(r\in\mathbb R\), define
\[
        C_r^\psi
        :=
        \left\{
        \sigma:
        \int\psi\,d\Pi_n(\sigma)\longrightarrow r
        \right\},
\]
and its pathwise core
\[
        S_{C_r^\psi}
        :=
        \left\{
        \sigma\in C_r^\psi:
        P_\sigma\left(
        \sigma_t\in C_r^\psi
        \text{ for every }t\ge0
        \right)=1
        \right\}.
\]
For \(\nu\in\mathcal M_\tau(\Omega)\), write
\[
        m_\psi(\nu):=\int\psi\,d\nu.
\]
If \(m_\psi(\nu)=r\), then
\[
        A_\nu\subset C_r^\psi.
\]

The scalar level \(C_r^\psi\) forgets most of the empirical profile:
distinct measures may have the same \(\psi\)-average. Nevertheless, the
transport of the full empirical limit set imposes a strong rigidity on
its pathwise core. When the scalar measure-valued evolution is analytic
in time, the core is not merely absorbing: it cannot be entered at any
finite time.

\subsection{Analytic isolation of macroscopic cores}
\label{subsec:analytic-core-isolation}

We shall use the following scalar analyticity property: for every probability
measure \(\nu\) on \(\Omega\),
\[
t\longmapsto \nu P_t\psi
\tag{$A_\psi$}
\]
is real analytic on \((0,\infty)\) and continuous at \(t=0\). For the
finite-range spin-flip dynamics on
\(\{-1,+1\}^{\mathbb Z^d}\) considered below, this follows from the
analytic-vector estimates for local observables established by Chazottes,
Collet and Redig \cite{ChazottesColletRedig2021}.

The empirical-limit formulation gives a deterministic characterization
of the pathwise core.

\begin{lemma}[Empirical characterization of a macroscopic core]
\label{lem:core-limitset-characterization}
For every \(\sigma\in\Omega\),
\[
        \sigma\in S_{C_r^\psi}
\]
if and only if
\[
        \nu P_t\psi=r
        \qquad
        \text{for every }\nu\in V(\sigma)
        \text{ and every }t\ge0.
        \tag{6.1}
\]
\end{lemma}

\begin{proof}
Suppose first that
\[
        \nu P_t\psi=r
        \qquad
        \text{for every }\nu\in V(\sigma)
        \text{ and every }t\ge0.
\]
By Corollary~\ref{cor:transport-empirical-limits}, on a common
\(P_\sigma\)-full event,
\[
        V(\sigma_t)=V(\sigma)P_t
        \qquad
        \text{for every }t\ge0.
\]
Hence every weak subsequential limit of \(\Pi_n(\sigma_t)\) has
\(\psi\)-average \(r\). Therefore every subsequential limit of the
bounded scalar sequence
\[
        \int\psi\,d\Pi_n(\sigma_t)
\]
equals \(r\), so the whole sequence converges to \(r\). Thus
\[
        \sigma_t\in C_r^\psi
        \qquad
        \text{for every }t\ge0
\]
on that event, and hence
\[
        \sigma\in S_{C_r^\psi}.
\]

Conversely, let \(\sigma\in S_{C_r^\psi}\). On the intersection of the
full-probability event in the definition of \(S_{C_r^\psi}\) with the
common transport event of
Corollary~\ref{cor:transport-empirical-limits}, we have
\[
        \sigma_t\in C_r^\psi,
        \qquad
        V(\sigma_t)=V(\sigma)P_t
\]
for every \(t\ge0\). Fix \(\nu\in V(\sigma)\). Then
\[
        \nu P_t\in V(\sigma_t),
\]
and since
\[
        \int\psi\,d\Pi_n(\sigma_t)\longrightarrow r,
\]
every measure in \(V(\sigma_t)\) has \(\psi\)-average \(r\). Hence
\[
        \nu P_t\psi=r.
\]
Since \(\nu\in V(\sigma)\) and \(t\ge0\) were arbitrary, (6.1) follows.
\end{proof}

\begin{proposition}[Finite-time isolation of macroscopic cores]
\label{prop:analytic-core-isolation}
Assume \textnormal{(A$_\psi$)}. Then \(S_{C_r^\psi}\) is dynamically
isolated. More precisely, for every deterministic initial configuration
\(\sigma\), on the common probability-one event of
Corollary~\ref{cor:transport-empirical-limits},
\[
        \sigma_t\in S_{C_r^\psi}
        \quad\Longleftrightarrow\quad
        \sigma\in S_{C_r^\psi}
        \qquad
        \text{for every }t\ge0.
        \tag{6.2}
\]
In particular, both \(S_{C_r^\psi}\) and
\(\Omega\setminus S_{C_r^\psi}\) are pathwise absorbing.
\end{proposition}

\begin{proof}
The forward-in-time implication follows directly from
Lemma~\ref{lem:core-limitset-characterization} and the semigroup
property. Indeed, if \(\sigma\in S_{C_r^\psi}\), then for every
\(\nu\in V(\sigma)\) and every \(s,t\ge0\),
\[
        (\nu P_t)P_s\psi
        =
        \nu P_{t+s}\psi
        =
        r.
\]
Since
\[
        V(\sigma_t)=V(\sigma)P_t
\]
on the common transport event,
Lemma~\ref{lem:core-limitset-characterization} gives
\[
        \sigma_t\in S_{C_r^\psi}
        \qquad
        \text{for every }t\ge0.
\]

For the converse, suppose that for some \(t_0>0\),
\[
        \sigma_{t_0}\in S_{C_r^\psi}
\]
on the common transport event. Then
\[
        V(\sigma_{t_0})
        =
        V(\sigma)P_{t_0}.
\]
Fix \(\nu\in V(\sigma)\). Since
\[
        \nu P_{t_0}\in V(\sigma_{t_0}),
\]
Lemma~\ref{lem:core-limitset-characterization}, applied to
\(\sigma_{t_0}\), yields
\[
        (\nu P_{t_0})P_s\psi=r
        \qquad
        \text{for every }s\ge0.
\]
Equivalently,
\[
        \nu P_t\psi=r
        \qquad
        \text{for every }t\ge t_0.
\]
By \textnormal{(A$_\psi$)}, the function
\[
        t\longmapsto \nu P_t\psi-r
\]
is real analytic on \((0,\infty)\). Since it vanishes on
\((t_0,\infty)\), the identity theorem gives
\[
        \nu P_t\psi=r
        \qquad
        \text{for every }t>0.
\]
Continuity at \(t=0\) then gives
\[
        \nu\psi=r.
\]
As \(\nu\in V(\sigma)\) was arbitrary,
\[
        \nu P_t\psi=r
        \qquad
        \text{for every }\nu\in V(\sigma)
        \text{ and every }t\ge0.
\]
Lemma~\ref{lem:core-limitset-characterization} therefore yields
\[
        \sigma\in S_{C_r^\psi}.
\]
This proves (6.2).
\end{proof}

Thus scalar pathwise confinement has a finite-time rigidity which does
not require stationarity of the empirical profile or injectivity of the
full measure semigroup. The transport identity keeps track of every
\(\nu\in V(\sigma)\), while analyticity prevents a scalar orbit
\(t\mapsto\nu P_t\psi\) from becoming permanently constant only after a
positive time.

\subsection{Confined strata and empirical tunnels}

Define
\[
        \mathcal I_r^\psi
        :=
        \left\{
        \nu\in\mathcal M_\tau(\Omega):
        m_\psi(\nu P_t)=r
        \text{ for every }t\ge0
        \right\}.
\]
Membership in \(\mathcal I_r^\psi\) does not require stationarity: the
measure-valued orbit may evolve while its \(\psi\)-average remains fixed.

For \(\nu\in\mathcal I_r^\psi\), define the empirical tunnel
\[
        \mathcal T(\nu)
        :=
        \bigcup_{s\ge0}A_{\nu P_s}.
\]

\begin{proposition}[Confined empirical tunnels]
\label{prop:confined-empirical-tunnel}
If \(\nu\in\mathcal I_r^\psi\), then
\[
        \mathcal T(\nu)\subset S_{C_r^\psi}.
\]
More precisely, for every \(s\ge0\) and every
\(\sigma\in A_{\nu P_s}\),
\[
        P_\sigma\left(
        \sigma_t\in A_{\nu P_{s+t}}\subset C_r^\psi
        \text{ for every }t\ge0
        \right)=1.
\]
In particular,
\[
        A_\nu\subset S_{C_r^\psi}.
\]
\end{proposition}

\begin{proof}
Fix \(s\ge0\) and \(\sigma\in A_{\nu P_s}\). By
Corollary~\ref{cor:transport-empirical-limits}, on a common
\(P_\sigma\)-full event,
\[
        \sigma_t\in A_{(\nu P_s)P_t}
        =
        A_{\nu P_{s+t}}
        \qquad
        \text{for every }t\ge0.
\]
Since \(\nu\in\mathcal I_r^\psi\),
\[
        m_\psi(\nu P_{s+t})=r
        \qquad
        \text{for every }t\ge0,
\]
and therefore
\[
        A_{\nu P_{s+t}}\subset C_r^\psi.
\]
Hence every point of \(\mathcal T(\nu)\) remains in \(C_r^\psi\) for
all future times, proving
\[
        \mathcal T(\nu)\subset S_{C_r^\psi}.
\]
The case \(s=0\) gives \(A_\nu\subset S_{C_r^\psi}\).
\end{proof}

If \(\nu\) is stationary and \(m_\psi(\nu)=r\), then
\[
        \mathcal T(\nu)=A_\nu.
\]
Thus stationary empirical strata are the degenerate tunnels. More
generally, a single macroscopic core may contain distinct moving
empirical tunnels, and hence different complete empirical histories,
while preserving the same scalar level \(r\).

\subsection{Non-confluence of empirical tunnels}

The preceding isolation result is scalar: it uses analyticity of the
projection
\[
        \nu P_t\longmapsto m_\psi(\nu P_t).
\]
For the Glauber dynamics considered below, a stronger rigidity holds at
the level of complete probability laws. Chazottes, Collet and Redig
\cite{ChazottesColletRedig2021} prove finite-time injectivity for the
class of finite-range spin-flip dynamics containing the heat-bath
Glauber dynamics: for arbitrary probability measures \(\mu,\nu\) on
\(\Omega\) and every \(t>0\),
\[
        \mu P_t=\nu P_t
        \quad\Longrightarrow\quad
        \mu=\nu.
\]

This immediately prevents distinct measure-valued orbits from merging.

\begin{proposition}[Finite-time non-confluence]
\label{prop:tunnel-nonconfluence}
Assume that \(P_t\) is injective on probability measures for every
\(t>0\). If, for some probability measures \(\mu,\nu\) and some
\(s,t\ge0\),
\[
        \mu P_t=\nu P_s,
\]
then one of the two initial laws lies on the forward orbit of the other.
More precisely, if \(t\ge s\), then
\[
        \nu=\mu P_{t-s},
\]
whereas if \(s\ge t\), then
\[
        \mu=\nu P_{s-t}.
\]
Hence two forward measure-valued orbits can meet only if one is a
time-shifted tail of the other.
\end{proposition}

\begin{proof}
Suppose \(t\ge s\). By the semigroup property,
\[
        (\mu P_{t-s})P_s
        =
        \mu P_t
        =
        \nu P_s.
\]
If \(s>0\), injectivity of \(P_s\) gives
\[
        \nu=\mu P_{t-s};
\]
if \(s=0\), this follows directly from the assumed equality. The case
\(s\ge t\) is symmetric.
\end{proof}

In terms of the empirical tunnels introduced above,
\[
        \mathcal T(\mu)
        :=
        \bigcup_{t\ge0}A_{\mu P_t},
\]
the proposition says that
\[
        \mathcal T(\mu)\cap\mathcal T(\nu)\neq\varnothing
\]
only if the two measure-valued orbits coincide up to a time shift.
Indeed, empirical strata with distinct labels are disjoint, so an
intersection implies
\[
        \mu P_t=\nu P_s
\]
for some \(s,t\ge0\). Thus empirical tunnels associated with
distinct semigroup orbits are disjoint. They may converge to the same
asymptotic law, but they cannot merge at any finite time.

The stationary case gives a stronger two-sided isolation.

\begin{corollary}[Dynamical isolation of stationary empirical strata]
\label{cor:stationary-isolation}
Assume that \(P_t\) is injective on probability measures for every
\(t>0\), and let \(\nu\) be stationary. Then, for every
\(\sigma\in\Omega\), on the common probability-one event of
Corollary~\ref{cor:transport-empirical-limits},
\[
        \sigma_t\in A_\nu
        \quad\Longleftrightarrow\quad
        \sigma\in A_\nu
        \qquad
        \text{for every }t\ge0.
\]
In particular, both \(A_\nu\) and \(\Omega\setminus A_\nu\) are
pathwise absorbing.
\end{corollary}

\begin{proof}
If \(\sigma\in A_\nu\), then
\[
        V(\sigma)=\{\nu\},
\]
and empirical transport gives
\[
        V(\sigma_t)
        =
        V(\sigma)P_t
        =
        \{\nu P_t\}
        =
        \{\nu\}
\]
for every \(t\ge0\). Hence \(\sigma_t\in A_\nu\).

Conversely, suppose that \(\sigma_t\in A_\nu\) for some \(t>0\). Then
\[
        V(\sigma)P_t
        =
        V(\sigma_t)
        =
        \{\nu\}.
\]
For every \(\rho\in V(\sigma)\),
\[
        \rho P_t=\nu=\nu P_t.
\]
Injectivity of \(P_t\) yields \(\rho=\nu\). Since \(V(\sigma)\) is
nonempty,
\[
        V(\sigma)=\{\nu\},
\]
so \(\sigma\in A_\nu\).
\end{proof}

The two isolation mechanisms therefore operate at different
resolutions. Proposition~\ref{prop:analytic-core-isolation} isolates a
scalar pathwise core without requiring stationarity or injectivity of
the measure semigroup. Corollary~\ref{cor:stationary-isolation} uses
the stronger measure-level injectivity to isolate an entire stationary
empirical stratum.

\subsection{Confined historic profiles}

The same transport principle applies when the empirical profile does
not converge. Let
\[
        K\subset\mathcal M_\tau(\Omega)
\]
be nonempty, compact and connected, and write
\[
        G_K:=\{\sigma:V(\sigma)=K\},
        \qquad
        KP_t:=\{\nu P_t:\nu\in K\}.
\]

\begin{proposition}[Confined historic classes]
\label{prop:confined-saturated-classes}
Suppose that
\[
        m_\psi(\nu P_t)=r
        \qquad
        \text{for every }\nu\in K
        \text{ and every }t\ge0.
\]
Then
\[
        G_K\subset S_{C_r^\psi},
\]
and, for every \(\sigma\in G_K\),
\[
        V(\sigma_t)=KP_t
        \qquad
        \text{for every }t\ge0
\]
almost surely. If moreover
\[
        KP_t=K
        \qquad
        \text{for every }t\ge0,
\]
then \(G_K\) is pathwise absorbing.
\end{proposition}

\begin{proof}
By Corollary~\ref{cor:transport-empirical-limits}, on a common
full-probability event,
\[
        V(\sigma_t)=KP_t
        \qquad
        \text{for every }t\ge0.
\]
Hence every subsequential limit of
\[
        \int\psi\,d\Pi_n(\sigma_t)
\]
is equal to \(r\). Since the sequence is bounded, it follows that
\[
        \int\psi\,d\Pi_n(\sigma_t)\longrightarrow r,
\]
and therefore
\[
        \sigma_t\in C_r^\psi
        \qquad
        \text{for every }t\ge0.
\]
Thus \(G_K\subset S_{C_r^\psi}\). If \(KP_t=K\) for every \(t\ge0\),
then
\[
        V(\sigma_t)=K
        \qquad
        \text{for every }t\ge0,
\]
so \(G_K\) is pathwise absorbing.
\end{proof}

The preceding results describe three levels of pathwise information:
\[
        S_{C_r^\psi},\qquad
        A_\nu,\qquad
        G_K.
\]
They correspond, respectively, to confinement of one asymptotic scalar
observable, a complete limiting empirical profile, and a complete
empirical limit set. The measure semigroup acts at the two finer
levels, while the scalar level retains only the projection
\[
        \nu P_t\longmapsto m_\psi(\nu P_t).
\]
Analyticity may already isolate the scalar core, whereas finite-time
injectivity yields rigidity of complete empirical profiles. Distinct
measure-valued trajectories may therefore remain dynamically separated
even when they induce the same macroscopic evolution.

\section{Applications to interacting particle systems}
\label{sec:ips-applications}

We now apply the preceding results to Glauber--Ising dynamics and to the
voter model. In both cases the transport theorem is model-independent;
the model-specific input concerns the evolution of translation-invariant
laws.

\subsection{Glauber--Ising dynamics}
\label{subsec:ising-setting}

Let
\[
        \Omega=\{-1,+1\}^{\mathbb Z^d},
        \qquad d\ge1,
\]
and let \((P_t)_{t\ge0}\) be the heat-bath Glauber dynamics at inverse
temperature \(\beta\) and zero external field. Set
\[
        M_n(\sigma)
        :=
        \frac1{|\Lambda_n|}
        \sum_{x\in\Lambda_n}\sigma_x,
\]
and
\[
        C_r:=\{\sigma:M_n(\sigma)\to r\},
        \qquad
        S_{C_r}
        :=
        \left\{
        \sigma\in C_r:
        P_\sigma(\sigma_t\in C_r\ \forall t\ge0)=1
        \right\}.
\]
For \(\nu\in\mathcal M_\tau(\Omega)\), write
\[
        m(\nu):=\int\sigma_0\,d\nu.
\]
Since
\[
        M_n(\sigma)=\int\sigma_0\,d\Pi_n(\sigma),
\]
one has
\[
        A_\nu\subset C_{m(\nu)}.
\]
Thus the empirical profile refines the scalar magnetization level.

\subsubsection{Stationary coexistence strata}
\label{subsec:ising-mixture-strata}

Assume phase coexistence, and let \(\mu^+\) and \(\mu^-\) denote the plus
and minus pure phases, with
\[
        m_\beta
        :=
        \int\sigma_0\,d\mu^+
        =
        -\int\sigma_0\,d\mu^-
        >0.
\]
For \(\lambda\in[0,1]\), set
\[
        \nu_\lambda
        :=
        \lambda\mu^+
        +(1-\lambda)\mu^-.
\]
Each \(\nu_\lambda\) is stationary and
\[
        m(\nu_\lambda)=(2\lambda-1)m_\beta.
\]

\begin{proposition}[Absorbing coexistence strata]
\label{prop:ising-mixture-strata}
For every \(\lambda\in[0,1]\),
\[
        \varnothing\neq A_{\nu_\lambda}
        \subset
        S_{C_{(2\lambda-1)m_\beta}},
\]
and \(A_{\nu_\lambda}\) is pathwise absorbing. Hence every
\[
        r\in[-m_\beta,m_\beta]
\]
contains a nonempty pathwise absorbing empirical stratum.
\end{proposition}

\begin{proof}
The generic-point theorem gives \(A_{\nu_\lambda}\neq\varnothing\).
Since \(\nu_\lambda\) is stationary, empirical transport gives
\[
        P_\sigma\left(
        \sigma_t\in A_{\nu_\lambda}
        \text{ for every }t\ge0
        \right)=1,
        \qquad \sigma\in A_{\nu_\lambda}.
\]
Finally,
\[
        A_{\nu_\lambda}
        \subset
        C_{m(\nu_\lambda)}
        =
        C_{(2\lambda-1)m_\beta}.
\]
\end{proof}

Equivalently, for \(r\in[-m_\beta,m_\beta]\), let
\[
        \lambda_r
        :=
        \frac12\left(1+\frac{r}{m_\beta}\right).
\]
Then
\[
        m(\nu_{\lambda_r})=r,
        \qquad
        A_{\nu_{\lambda_r}}\subset S_{C_r}.
\]

For \(0<\lambda<1\),
\[
        \nu_\lambda(A_{\nu_\lambda})=0.
\]
Indeed, a \(\nu_\lambda\)-typical configuration is generic for one of
the two ergodic components \(\mu^+\) and \(\mu^-\), rather than for
their nontrivial mixture. Thus a nonergodic equilibrium law may label a
nonempty pathwise absorbing empirical stratum to which it assigns zero
mass.

In dimension two this family exhausts the translation-invariant
stationary laws. Indeed, translation-invariant stationary measures for
the Glauber dynamics are Gibbs measures \cite{HolleyStroock77}, and the
Aizenman--Higuchi classification \cite{Aizenman80,Higuchi81} gives, for
\(\beta>\beta_c\),
\[
        \mathcal I_{\mathrm{stat}}^\tau
        =
        \left\{
        \lambda\mu^++(1-\lambda)\mu^-:
        \lambda\in[0,1]
        \right\}.
\]
Consequently, for every \(r\in[-m_\beta,m_\beta]\),
\(\nu_{\lambda_r}\) is the unique translation-invariant stationary law
of magnetization \(r\). By
Corollary~\ref{cor:stationary-isolation}, its empirical stratum is
dynamically isolated:
\[
        \sigma_t\in A_{\nu_{\lambda_r}}
        \quad\Longleftrightarrow\quad
        \sigma\in A_{\nu_{\lambda_r}}
        \qquad
        \text{for every }t\ge0
\]
on the common full-probability event. Thus no configuration can enter
or leave a stationary empirical stratum at finite time.

The strata \(A_{\nu_\lambda}\) also admit an explicit random
realization. Let
\[
        R_k=k^2,
        \qquad
        C_k=\Lambda_{R_k}\setminus\Lambda_{R_{k-1}},
        \qquad k\ge1.
\]
Independently for each \(k\), choose a Bernoulli variable \(S_k\) with
parameter \(\lambda\), and conditionally on \(S_k\) sample
\[
        \eta_k\sim
        \begin{cases}
        \mu^+, & S_k=1,\\
        \mu^-, & S_k=0.
        \end{cases}
\]
Define
\[
        \sigma_x=\eta_k(x),
        \qquad x\in C_k,
\]
with an arbitrary convention on the finite innermost box, and denote
the resulting law by \(Q_\lambda^{\rm shell}\).

\begin{proposition}[Shell sampling]
\label{prop:shell-sampling}
For every \(\lambda\in[0,1]\),
\[
        Q_\lambda^{\rm shell}(A_{\nu_\lambda})=1.
\]
Consequently,
\[
        Q_\lambda^{\rm shell}
        \bigl(S_{C_{(2\lambda-1)m_\beta}}\bigr)=1,
\]
and for \(Q_\lambda^{\rm shell}\)-almost every \(\sigma\),
\[
        P_\sigma\left(
        \sigma_t\in A_{\nu_\lambda}
        \text{ for every }t\ge0
        \right)=1.
\]
\end{proposition}

\begin{proof}
Let \(f\) be a bounded local function with support \(\Delta_f\), and put
\[
        a_f:=\nu_\lambda(f).
\]
Set
\[
        C_k^\circ
        :=
        \{x\in C_k:x+\Delta_f\subset C_k\}.
\]
For \(x\in C_k^\circ\),
\[
        f(\tau_x\sigma)=f(\tau_x\eta_k).
\]
Hence the variables
\[
        Y_k
        :=
        \sum_{x\in C_k^\circ}
        \bigl(f(\tau_x\eta_k)-a_f\bigr)
\]
are independent and centered, with
\[
        \operatorname{Var}(Y_k)
        \le
        4\|f\|_\infty^2|C_k|^2.
\]

Since \(R_k=k^2\),
\[
        |C_k|=O(k^{2d-1}),
        \qquad
        |\Lambda_{R_k}|\asymp k^{2d},
\]
and therefore
\[
        \sum_{k\ge1}
        \frac{\operatorname{Var}(Y_k)}
             {|\Lambda_{R_k}|^2}
        <\infty.
\]
Kolmogorov's convergence theorem and Kronecker's lemma give
\[
        \frac1{|\Lambda_{R_K}|}
        \sum_{k=1}^K Y_k
        \longrightarrow0
        \qquad\text{almost surely}.
\]

Since \(\Delta_f\) is finite,
\[
        |C_k\setminus C_k^\circ|
        =
        O(k^{2d-2}),
\]
so
\[
        \frac{\sum_{k\le K}|C_k\setminus C_k^\circ|}
             {|\Lambda_{R_K}|}
        =O(K^{-1}).
\]
It follows that
\[
        \frac1{|\Lambda_{R_K}|}
        \sum_{x\in\Lambda_{R_K}}f(\tau_x\sigma)
        \longrightarrow
        \nu_\lambda(f)
        \qquad\text{almost surely}.
\]

If \(R_{K-1}\le n<R_K\), then
\[
        \Lambda_n\setminus\Lambda_{R_{K-1}}
        \subset C_K,
        \qquad
        \frac{|C_K|}{|\Lambda_{R_{K-1}}|}
        =O(K^{-1}),
\]
and therefore, uniformly for \(R_{K-1}\le n<R_K\),
\[
\left|
\frac1{|\Lambda_n|}
\sum_{x\in\Lambda_n}f(\tau_x\sigma)
-
\frac1{|\Lambda_{R_{K-1}}|}
\sum_{x\in\Lambda_{R_{K-1}}}f(\tau_x\sigma)
\right|
=
O_f(K^{-1}).
\]
Thus
\[
        \frac1{|\Lambda_n|}
        \sum_{x\in\Lambda_n}f(\tau_x\sigma)
        \longrightarrow
        \nu_\lambda(f)
        \qquad\text{almost surely}.
\]
Applying this simultaneously to a countable convergence-determining
family of bounded local functions yields
\[
        \Pi_n(\sigma)\Rightarrow\nu_\lambda
        \qquad
        Q_\lambda^{\rm shell}\text{-almost surely}.
\]
The remaining assertions follow from
Proposition~\ref{prop:ising-mixture-strata}.
\end{proof}

\subsubsection{Pure phases and the residual empirical sector}
\label{subsec:ising-residual-sector}

The two endpoints of the stationary family are the pure phases,
\[
        \nu_1=\mu^+,
        \qquad
        \nu_0=\mu^-.
\]
Define the residual empirical sector
\[
        N
        :=
        \Omega\setminus
        \bigl(A_{\mu^+}\cup A_{\mu^-}\bigr).
\]

\begin{theorem}[Dynamical separation of empirical phases]
\label{thm:ising-dynamical-separation}
Assume \(d=2\) and \(\beta>\beta_c\). Then
\[
        \Omega
        =
        A_{\mu^+}\mathbin{\dot\cup}
        A_{\mu^-}\mathbin{\dot\cup}
        N
\]
is a decomposition into three pathwise absorbing sets. More precisely,
for every deterministic initial configuration \(\sigma\), on the common
full-probability event of
Corollary~\ref{cor:transport-empirical-limits},
\[
        \mathbf 1_{A_{\mu^\pm}}(\sigma_t)
        =
        \mathbf 1_{A_{\mu^\pm}}(\sigma),
        \qquad t\ge0,
\]
and
\[
        \mathbf 1_N(\sigma_t)
        =
        \mathbf 1_N(\sigma),
        \qquad t\ge0.
\]

Moreover, \(A_{\mu^+}\) and \(A_{\mu^-}\) are dense meagre subsets of
\(\Omega\), whereas \(N\) is comeagre.
\end{theorem}

\begin{proof}
Since \(\mu^\pm\) are stationary,
Corollary~\ref{cor:stationary-isolation} shows that
\(A_{\mu^\pm}\) and their complements are pathwise absorbing. Hence
membership in each of the three sets is constant along the trajectory.

The sets \(A_{\mu^\pm}\) are Borel and invariant under finite
modifications, hence each is either meagre or comeagre. Spin flip
exchanges them, so they have the same Baire category. Since they are
disjoint, they cannot both be comeagre, and therefore both are
meagre.

Finally, \(\mu^\pm\) are translation-ergodic with full support and
\[
        \mu^\pm(A_{\mu^\pm})=1.
\]
Thus every nonempty open set meets both strata. Hence
\(A_{\mu^\pm}\) are dense and \(N\) is comeagre.
\end{proof}

The set \(N\) is not a third equilibrium phase, but the residual
sector obtained after removing the two pure empirical phase strata.
If \(\rho\) is any translation-invariant ergodic probability measure
with
\[
        \rho\neq\mu^+,\mu^-,
\]
then
\[
        \rho(A_\rho)=1
\]
by the spatial ergodic theorem, and hence
\[
        \rho(N)=1.
\]
Since \(N\) is pathwise absorbing,
\[
        \rho P_t(N)=1
        \qquad
        \text{for every }t\ge0.
\]

\subsubsection{Families of confined tunnels at fixed magnetization}
\label{subsec:ising-tunnel-families}

We now examine the internal structure of \(N\) at fixed magnetization.
Let
\[
        \pi_0
        :=
        \operatorname{Ber}(1/2)^{\otimes\mathbb Z^d},
        \qquad
        \rho_t:=\pi_0P_t.
\]
By spin-flip symmetry,
\[
        m(\rho_t)=0
        \qquad
        \text{for every }t\ge0.
\]

Fix
\[
        r\in(-m_\beta,m_\beta).
\]
For
\[
        0\le a<1-\frac{|r|}{m_\beta},
\]
set
\[
        b_{r,a}
        :=
        \frac12
        \left(
        1+\frac{r}{(1-a)m_\beta}
        \right),
        \qquad
        \eta_{r,a}
        :=
        a\pi_0+(1-a)\nu_{b_{r,a}}.
\]
Then \(b_{r,a}\in(0,1)\), and since \(\nu_{b_{r,a}}\) is stationary,
\[
        \eta_{r,a}P_t
        =
        a\rho_t+(1-a)\nu_{b_{r,a}}.
\]
Moreover,
\[
        m(\eta_{r,a}P_t)
        =
        a\,m(\rho_t)
        +(1-a)m(\nu_{b_{r,a}})
        =
        r
\]
for every \(t\ge0\).

\begin{proposition}[Families of confined empirical tunnels]
\label{prop:ising-tunnel-families}
For every \(r\in(-m_\beta,m_\beta)\) and every
\[
        0\le a<1-\frac{|r|}{m_\beta},
\]
the empirical tunnel
\[
        \mathcal T(\eta_{r,a})
        :=
        \bigcup_{s\ge0}A_{\eta_{r,a}P_s}
\]
satisfies
\[
        \mathcal T(\eta_{r,a})
        \subset
        N\cap S_{C_r}.
\]
More precisely, for every \(s\ge0\) and every
\(\sigma\in A_{\eta_{r,a}P_s}\),
\[
        P_\sigma\left(
        \sigma_t\in A_{\eta_{r,a}P_{s+t}}
        \text{ for every }t\ge0
        \right)=1.
\]

For \(a=0\),
\[
        \eta_{r,0}
        =
        \nu_{\lambda_r},
        \qquad
        \lambda_r
        =
        \frac12\left(1+\frac{r}{m_\beta}\right),
\]
and hence
\[
        \mathcal T(\eta_{r,0})
        =
        A_{\nu_{\lambda_r}}.
\]
For \(a>0\), the corresponding tunnel is nonstationary whenever
\((\rho_t)_{t\ge0}\) is nonstationary.
\end{proposition}

\begin{proof}
Since
\[
        m(\eta_{r,a}P_t)=r
        \qquad
        \text{for every }t\ge0,
\]
we have \(\eta_{r,a}\in\mathcal I_r^\psi\). Hence
Proposition~\ref{prop:confined-empirical-tunnel} gives
\[
        \mathcal T(\eta_{r,a})\subset S_{C_r}
\]
and, for every \(s\ge0\) and every
\(\sigma\in A_{\eta_{r,a}P_s}\),
\[
        P_\sigma\left(
        \sigma_t\in A_{\eta_{r,a}P_{s+t}}
        \text{ for every }t\ge0
        \right)=1.
\]

Every measure \(\eta_{r,a}P_s\) has magnetization \(r\), whereas
\[
        m(\mu^\pm)=\pm m_\beta.
\]
Since \(r\in(-m_\beta,m_\beta)\),
\[
        A_{\eta_{r,a}P_s}
        \cap
        \bigl(A_{\mu^+}\cup A_{\mu^-}\bigr)
        =
        \varnothing
\]
for every \(s\ge0\). Thus
\[
        \mathcal T(\eta_{r,a})\subset N.
\]

If \(a=0\), then
\[
        b_{r,0}=\lambda_r,
        \qquad
        \eta_{r,0}=\nu_{\lambda_r},
\]
which is stationary. If \(a>0\) and
\(\eta_{r,a}P_t=\eta_{r,a}\), then
\[
        a\rho_t+(1-a)\nu_{b_{r,a}}
        =
        a\pi_0+(1-a)\nu_{b_{r,a}},
\]
and therefore
\[
        \rho_t=\pi_0.
\]
Thus nonstationarity of \((\rho_t)_{t\ge0}\) implies
nonstationarity of the corresponding tunnel.
\end{proof}

\subsubsection{The centered core and the canonical Bernoulli quench}
\label{subsec:centered-core}

For \(r=0\),
\[
        \eta_{0,a}
        =
        a\pi_0+(1-a)\nu_{1/2},
        \qquad
        0\le a<1,
\]
where
\[
        \nu_{1/2}
        =
        \frac12(\mu^++\mu^-).
\]

The formula extends at $a=1$ to $\eta_{0,1}=\pi_0$. Since $m(\rho_t)=0$ for every $t\ge0$, 
Proposition~\ref{prop:confined-empirical-tunnel} gives
\[
        \mathcal T(\pi_0)
        :=
        \bigcup_{t\ge0}A_{\rho_t}
        \subset S_{C_0},
\]
and for every \(s\ge0\) and every \(\sigma\in A_{\rho_s}\),
\[
        P_\sigma\left(
        \sigma_t\in A_{\rho_{s+t}}
        \text{ for every }t\ge0
        \right)=1.
\]

The canonical quench tunnel is distinct from the stationary stratum
\(A_{\nu_{1/2}}\). Since \(\nu_{1/2}\) is stationary and
\(\pi_0\neq\nu_{1/2}\), finite-time non-confluence gives
\[
        \rho_t\neq\nu_{1/2}
        \qquad
        \text{for every }t<\infty,
\]
and therefore
\[
        \mathcal T(\pi_0)\cap A_{\nu_{1/2}}
        =
        \varnothing.
\]

Since \(\pi_0\) is translation-ergodic,
\[
        \pi_0(A_{\pi_0})=1,
        \qquad
        \pi_0(S_{C_0})=1.
\]
For every finite \(t\), \(\rho_t\) is also translation-ergodic: under
the graphical construction it is the law of a translation-equivariant
factor of the ergodic product of the initial field and the graphical
environment. Hence
\[
        \rho_t(A_{\rho_t})=1,
        \qquad
        \rho_t(S_{C_0})=1.
\]

Assume now
\[
        d=2,
        \qquad
        \beta>\beta_c.
\]
By the Aizenman--Higuchi classification
\cite{Aizenman80,Higuchi81}, every zero-field Gibbs state is of the
form
\[
        \lambda\mu^++(1-\lambda)\mu^-.
\]
A typical configuration is therefore generic for one of the two pure
phases and has asymptotic magnetization \(\pm m_\beta\). Hence
\[
        \nu(S_{C_0})=0
\]
for every zero-field Gibbs state \(\nu\).

In particular,
\[
        Q^{\rm shell}_{1/2}(A_{\nu_{1/2}})=1,
        \qquad
        \nu_{1/2}(A_{\nu_{1/2}})=0.
\]

\begin{proposition}[Weak relaxation of the centered quench]
\label{prop:centered-relaxation}
Assume \(d=2\) and \(\beta>\beta_c\). Then
\[
        \rho_t
        \Rightarrow
        \nu_{1/2}
        \qquad
        \text{as }t\to\infty.
\]
\end{proposition}

\begin{proof}
By the attractor theorem of Jahnel and Köppl
\cite[Theorem~10 and Remark~8]{JahnelKoppl2023}, every weak limit point
of \((\rho_t)_{t\ge0}\) is a Gibbs measure for the zero-field Ising
specification.

The law \(\pi_0\) is invariant under global spin flip, and the
zero-field heat-bath semigroup commutes with spin flip. Hence every
weak limit point is spin-flip invariant. By the Aizenman--Higuchi
classification \cite{Aizenman80,Higuchi81}, it must equal
\[
        \nu_{1/2}
        =
        \frac12(\mu^++\mu^-).
\]
Since \(\mathcal P(\Omega)\) is compact, the whole family converges.
\end{proof}

For every finite \(t\),
\[
        \rho_t(S_{C_0})=1,
        \qquad
        \nu_{1/2}(S_{C_0})=0,
\]
and therefore
\[
        \rho_t\perp\nu_{1/2}.
\]
Thus weak relaxation to \(\nu_{1/2}\) occurs through measures that
remain singular with respect to the limiting equilibrium law at every
finite time.

Finally, \(S_{C_0}\) is large both topologically and
thermodynamically. Since
\[
        A_{\pi_0}\subset S_{C_0}
\]
and \(\pi_0\) is the measure of maximal entropy of the full two-shift,
the generic-stratum entropy formula gives full Bowen entropy.
Likewise,
\[
        A_{\nu_{1/2}}\subset S_{C_0},
\]
and \(\nu_{1/2}\) is an equilibrium measure for the Ising potential
\(\varphi_\beta\), so the generic-stratum pressure formula gives full
Ising pressure.

\begin{theorem}[Maximal size of an equilibrium-invisible core]
\label{thm:ising-maximal-core}
If \(d=2\) and \(\beta>\beta_c\), then
\[
        \nu(S_{C_0})=0
\]
for every zero-field Gibbs state \(\nu\), while
\[
        h_{\mathrm{top}}^B(S_{C_0})=\log2,
        \qquad
        P^B(S_{C_0},\varphi_\beta)=P(\varphi_\beta).
\]
The full entropy is carried by \(A_{\pi_0}\), whereas the full Ising
pressure is carried by \(A_{\nu_{1/2}}\).
\end{theorem}

\subsubsection{Historic empirical regions}
\label{subsec:ising-historic}

The preceding constructions concerned stationary strata and moving empirical tunnels. We now turn to configurations whose empirical profile does not converge.

Let
\[
        K_\beta
        :=
        \{
        \lambda\mu^++(1-\lambda)\mu^-:
        \lambda\in[0,1]
        \}.
\]
Since every element of \(K_\beta\) is stationary,
\[
        K_\beta P_t=K_\beta
        \qquad
        \text{for every }t\ge0.
\]

\begin{proposition}[A pathwise absorbing historic Ising region]
\label{prop:ising-historic-region}
The saturated set
\[
        G_{K_\beta}
        :=
        \{\sigma:V(\sigma)=K_\beta\}
\]
is nonempty and pathwise absorbing. Moreover, for every
\(\sigma\in G_{K_\beta}\),
\[
        \operatorname{Acc}_{n\to\infty}\{M_n(\sigma)\}
        =
        [-m_\beta,m_\beta],
\]
and, on a common probability-one event,
\[
        \operatorname{Acc}_{n\to\infty}\{M_n(\sigma_t)\}
        =
        [-m_\beta,m_\beta]
        \qquad
        \text{for every }t\ge0.
\]

More strongly, for every \(r\in[-m_\beta,m_\beta]\) there exists a
subsequence \((n_k)\), determined by the initial configuration and
independent of time, such that
\[
        M_{n_k}(\sigma_t)\longrightarrow r
        \qquad
        \text{for every }t\ge0
\]
on the same probability-one event. In particular,
\[
        G_{K_\beta}\cap C_r=\varnothing
        \qquad
        \text{for every }r\in[-1,1].
\]
\end{proposition}

\begin{proof}
The saturated-set theorem gives
\[
        G_{K_\beta}\neq\varnothing,
\]
and limit-set transport gives
\[
        V(\sigma_t)=K_\beta
        \qquad
        \text{for every }t\ge0
\]
almost surely whenever \(V(\sigma)=K_\beta\).

Since
\[
        M_n(\eta)
        =
        \int\xi_0\,d\Pi_n(\eta)(\xi)
\]
and \(\nu\mapsto m(\nu)\) is continuous,
\[
        \operatorname{Acc}_{n\to\infty}\{M_n(\eta)\}
        =
        m(V(\eta)).
\]
For \(V(\eta)=K_\beta\),
\[
        m(K_\beta)
        =
        [-m_\beta,m_\beta],
\]
which proves the accumulation-set assertions.

Fix \(r\in[-m_\beta,m_\beta]\). Since
\(\nu_{\lambda_r}\in V(\sigma)\), there exists a subsequence
\((n_k)\) such that
\[
        \Pi_{n_k}(\sigma)\Rightarrow\nu_{\lambda_r}.
\]
Since \(\nu_{\lambda_r}\) is stationary, pathwise empirical transport
along the same subsequence gives, on a common full-probability event,
\[
        \Pi_{n_k}(\sigma_t)\Rightarrow\nu_{\lambda_r}
        \qquad
        \text{for every }t\ge0.
\]
Testing against \(\xi\mapsto\xi_0\) yields
\[
        M_{n_k}(\sigma_t)\longrightarrow r
        \qquad
        \text{for every }t\ge0.
\]
Since the full sequence has the whole interval
\([-m_\beta,m_\beta]\) as its set of accumulation points, it cannot
converge to any \(r\).
\end{proof}

The Ising application thus yields three complementary empirical
structures. The stationary strata
\[
        A_{\nu_\lambda}
\]
are fixed by the measure semigroup; the tunnels
\[
        \mathcal T(\eta_{r,a})\subset S_{C_r}
\]
describe nonstationary empirical evolution at fixed magnetization; and
\(G_{K_\beta}\) carries a nontrivial empirical limit set. In the last
case, the magnetization retains the full accumulation interval
\[
        [-m_\beta,m_\beta]
\]
at every time.

These sets are also compatible with the Besicovitch equivalence of
Section~\ref{sec:besicovitch}: configurations at zero Besicovitch
distance have the same empirical limit set, and this equivalence is
preserved pathwise by the canonical graphical coupling.

\subsection{The voter model}
\label{subsec:voter}

We now turn to a model in which confinement has a different origin.
Consider the voter model on
\[
        \Omega=\{0,1\}^{\mathbb Z^d},
\]
with translation-invariant finite-range symmetric voting kernel. Let
\[
        \psi(\eta)=\eta_0
\]
and
\[
        C_\rho
        :=
        \left\{
        \eta:
        \frac1{|\Lambda_n|}
        \sum_{x\in\Lambda_n}\eta_x
        \longrightarrow\rho
        \right\},
        \qquad
        \rho\in[0,1].
\]
For a translation-invariant probability measure \(\nu\), write
\[
        \rho(\nu):=\int\eta_0\,d\nu.
\]

The voter generator satisfies
\[
        L\eta_0
        =
        \sum_zp(z)(\eta_z-\eta_0).
\]
Translation invariance therefore gives
\[
        \int L\eta_0\,d\nu=0,
\]
and hence
\[
        {
        \rho(\nu P_t)=\rho(\nu),
        \qquad t\ge0.
        }
\]
Thus every translation-invariant measure of density \(\rho\) belongs to
the confined measure class \(\mathcal I_\rho^\psi\). Applying
Proposition~\ref{prop:confined-empirical-tunnel} yields:

\begin{theorem}[Conserved-density empirical tunnels for the voter model]
\label{thm:voter-empirical-tunnels}
Let \(\nu\) be any translation-invariant probability measure on
\(\{0,1\}^{\mathbb Z^d}\) with density
\[
        \rho=\int\eta_0\,d\nu.
\]
Then
\[
        {
        A_\nu\subset S_{C_\rho},
        \qquad
        \mathcal T(\nu)
        :=
        \bigcup_{t\ge0}A_{\nu P_t}
        \subset S_{C_\rho}.
        }
\]
More precisely, if \(\eta\in A_{\nu P_s}\), then
\[
        P_\eta\left(
        \eta_t\in A_{\nu P_{s+t}}
        \text{ for every }t\ge0
        \right)=1.
\]
\end{theorem}

No stationarity assumption on \(\nu\) is required: conservation of a single
macroscopic density confines the full measure-valued empirical evolution to
one density level.

For \(\rho\in[0,1]\), let
\[
        \pi_\rho
        :=
        \operatorname{Ber}(\rho)^{\otimes\mathbb Z^d}.
\]
Since \(\pi_\rho\) is translation-ergodic,
\[
        \pi_\rho(A_{\pi_\rho})=1.
\]

\begin{corollary}[Typical voter cores]
\label{cor:voter-typical-cores}
For every \(\rho\in[0,1]\),
\[
        \pi_\rho(S_{C_\rho})=1,
\]
and
\[
        \mathcal T(\pi_\rho)
        =
        \bigcup_{t\ge0}A_{\pi_\rho P_t}
        \subset S_{C_\rho}.
\]
\end{corollary}

Thus, in contrast with the Glauber--Ising case, where the canonical
Bernoulli tunnel is confined by spin-flip symmetry only at zero
magnetization, the voter model provides a canonical Bernoulli tunnel
at every density level.

The same conservation law also produces confined historic empirical
classes. Let
\[
        K\subset M_\tau(\Omega)
\]
be nonempty, compact, and connected, and assume that every
$\nu\in K$ has density $\rho$. Since
\[
        \rho(\nu P_t)=\rho(\nu)=\rho
        \qquad
        \text{for every }\nu\in K,\ t\geq0,
\]
Proposition~\ref{prop:confined-saturated-classes} gives the following.

\begin{corollary}[Historic voter classes at fixed density]
Let $K\subset M_\tau(\Omega)$ be nonempty, compact, and connected,
and suppose that
\[
        \int \eta_0\,d\nu=\rho
        \qquad
        \text{for every }\nu\in K.
\]
Then
\[
        G_K\subset SC_\rho,
\]
and, for every $\eta\in G_K$,
\[
        V(\eta_t)=K P_t
        \qquad
        \text{for every }t\geq0
\]
almost surely on a common probability-one event.

If moreover
\[
        K P_t=K
        \qquad
        \text{for every }t\geq0,
\]
then $G_K$ is pathwise absorbing.
\end{corollary}

Thus density conservation confines not only individual empirical
tunnels but also entire connected sets of empirical accumulation
measures.

Whenever the voter model admits a translation-ergodic stationary measure
\(\nu_\rho\) of density \(\rho\), one obtains in addition the fixed
absorbing stratum
\[
        A_{\nu_\rho}\subset S_{C_\rho}.
\]
Thus the same macroscopic core may contain both a nonstationary Bernoulli tunnel and a stationary absorbing stratum.

\section{Discussion}
\label{sec:discussion}

The transport principle separates microscopic randomness from empirical
evolution. Individual spins evolve randomly, while the spatial empirical
profiles of a deterministic configuration are transported by the measure
semigroup. This distinction becomes important when a scalar observable is
too coarse: configurations with the same asymptotic magnetization or density
may carry different empirical laws and follow different dynamical histories.

Two forms of finite-time rigidity emerge from this picture. Analyticity of
the scalar evolutions \(t\mapsto \nu P_t\psi\) makes the corresponding
pathwise macroscopic cores dynamically isolated: once a trajectory is
confined to a fixed empirical level for all future times, analytic
continuation forces that confinement to extend back to the initial time.
Finite-time injectivity acts at the finer level of complete empirical
profiles: distinct tunnels cannot merge unless they belong to the same
semigroup orbit, and stationary empirical strata cannot be entered from
outside.

For low-temperature Ising dynamics these two levels coexist. The pure
empirical strata and their complement give a decomposition into dynamically
isolated sectors, while the residual sector contains a continuum of
stationary coexistence strata together with nonstationary tunnels and
historic classes. Thus the pathwise decomposition of configuration space is
considerably finer than the equilibrium phase decomposition.

The centered Ising example also separates finite-time empirical geometry
from asymptotic relaxation. The Bernoulli orbit \((\rho_t)_{t\ge0}\)
converges weakly to the coexistence measure \(\nu_{1/2}\), while its
empirical tunnel remains disjoint from \(A_{\nu_{1/2}}\) at every finite
time. In fact, \(\rho_t\perp\nu_{1/2}\) for every finite \(t\). At the same
time, the centered core is null under every equilibrium Gibbs state, typical
under the symmetric Bernoulli quench, and maximal in both Bowen entropy and
Ising pressure. Historic classes provide a different form of persistence:
an entire set of empirical accumulation measures, rather than a single
empirical law, may be preserved pathwise.

Several extensions suggest themselves. The finite-range assumption enters
the transport proof through graphical localization and spatial
concentration, so quasi-local dynamics are a natural next setting. A second
direction is to go beyond the law of large numbers and study fluctuations of
the transported empirical profiles.

\bibliography{empirical}

\end{document}